\documentclass{article}
\usepackage{color, xcolor, colortbl}
\usepackage{graphicx,epstopdf}
\usepackage{geometry}
\usepackage{enumerate}
\usepackage{amsmath,amssymb,amsthm}
\usepackage{algorithm}
\usepackage{algorithmic}
\usepackage{caption}
\usepackage{array}
\usepackage{bm}
\usepackage{appendix}
\usepackage{multirow}
\usepackage{braket}
\usepackage[english]{babel}
\usepackage{aliascnt}
\usepackage[hypertexnames=false]{hyperref}
\usepackage[capitalize]{cleveref}
\usepackage[sort&compress,square,numbers]{natbib}
\usepackage{adjustbox}
\usepackage{xspace}
\usepackage[roman]{complexity}
\usepackage{soul}
\usepackage{tikz}
\usetikzlibrary{quantikz}
\usepackage{rotating}
\usepackage{setspace}
\usepackage{fancyhdr}
\usepackage{float}
\usepackage{placeins}
\usepackage{subfig}
\usepackage{tikz,graphicx}
\usepackage{float}
\usetikzlibrary{arrows.meta,positioning,fit,calc}
\crefname{rem}{Remark}{Remarks}
\Crefname{rem}{Remark}{Remarks}

\usepackage{authblk}

\newcommand{\abs}[1]{\left\lvert#1\right\rvert}
\newcommand{\norm}[1]{\left\lVert#1\right\rVert}

\newcommand{\dd}{\,\mathrm{d}}

\newcommand{\RR}{\mathbb{R}}

\newcommand{\eps}{\varepsilon}

\theoremstyle{plain}

\newtheorem{thm}{\protect\theoremname}

\crefname{thm}{Theorem}{Theorems}
\Crefname{thm}{Theorem}{Theorems}

\newaliascnt{lemma}{thm}
\newtheorem{lemma}[lemma]{\protect\lemmaname}
\aliascntresetthe{lemma}

\newaliascnt{prop}{thm}

\aliascntresetthe{prop}

\newaliascnt{cor}{thm}

\aliascntresetthe{cor}

\newaliascnt{rem}{thm}
\newtheorem{rem}[rem]{\protect\remarkname}
\aliascntresetthe{rem}

\newaliascnt{assumption}{thm}

\aliascntresetthe{assumption}

\newaliascnt{defn}{thm}

\aliascntresetthe{defn}

\newaliascnt{notation}{thm}

\aliascntresetthe{notation}

\newaliascnt{fact}{thm}

\aliascntresetthe{fact}

\providecommand{\definitionname}{Definition}
\providecommand{\assumptionname}{Assumption}
\providecommand{\corollaryname}{Corollary}
\providecommand{\lemmaname}{Lemma}
\providecommand{\propositionname}{Proposition}
\providecommand{\remarkname}{Remark}
\providecommand{\theoremname}{Theorem}

\title{Optimal Long-time Trotter Convergence for Many-body Coulomb Systems}

\author[1,2]{Di Fang}
\author[1,2]{Jiaqi Zhang}

\affil[1]{Department of Mathematics, Duke University}
\affil[2]{Duke Quantum Center, Duke University}

\date{} 

\begin{document}
\maketitle

\begin{abstract}
Simulating many-body Coulomb dynamics is central to quantum computational chemistry, yet the Coulomb singularity can cause
severe order reduction in Trotter formulas.
Even for the hydrogen ground state, the one-step error has order $5/4$ regardless of the formal order of the formula. Summing the local error bounds guarantees a global convergence
rate of only $1/4$. Since the one-step estimate is sharp, the challenge is to quantify cancellation across time steps. In this work, we prove that Lie-Trotter splitting converges with order $3/4$ for every initial state in the domain
of the many-body Hamiltonian.
Our estimate retains the $N^{4.5}$ dependence on the particle number $N$. 
For a ground-state electron and a moving nucleus, we establish a matching global lower bound for every finite Trotter formula with fixed real coefficients and arbitrary formal order $p\ge1$.
Surprisingly, the first-order Trotter formula already attains the optimal
convergence rate of $3/4$.
The key is to 
identify a new error accumulation mechanism by tracking
the Fourier phases generated by free propagation in the relative coordinate of each interacting pair. Over $L$ time steps, the resulting cancellation reduces the
accumulation factor for the leading singular terms from $L$ to $\sqrt{L}$. This mechanism may be of independent interest in the analysis
of dispersive equations with singular potentials. Our results suggest that the continuum itself can serve as an algorithmic resource for quantum simulation.
\end{abstract}

\tableofcontents

\section{Introduction}
Many-body Coulomb systems describe the interactions among electrons and nuclei that govern electronic structure and molecular dynamics.
Simulating these systems is a central problem in quantum chemistry and a major application of quantum computing, see, e.g.,~\cite{KassalWhitfieldPerdomoOrtizYungAspuruGuzik2011,McArdleEndoAspuruGuzikBenjaminYuan2020,BauerBravyiMottaChan2020,McCleanRubinLeeHarriganOBrienEtAl2021}.
In the continuum, the kinetic and potential operators $A$ and $V$ are unbounded. The Coulomb interaction is long-ranged and singular at particle collisions. For $N$ particles, the number of pairs
grows quadratically, while the discretized Hilbert space dimension grows exponentially even for a fixed one-particle basis.

Trotter formulas, also known as splitting methods, have been widely studied in numerical analysis and quantum simulation (see, e.g.,~\cite{Trotter1959,Strang1968,Suzuki1993,Lloyd1996,McLachlanQuispel2002,Lubich2008book,JinMarkowichSparber2011,ChildsSu2019,LasserLubich2020,ChildsSuTranEtAl2020,SuHuangCampbell2021,BlanesCasasMurua2024}).
Examples include error bounds for classes of initial states, such as low-energy states, and for specific observables~\cite{SahinogluSomma2020,AnFangLin2021,ZhaoZhouShawEtAk2021,FangTres2023,BornsWeilFang2022,HuangTongFangSu2023,ZengSunJiangZhao2022,GongZhouLi2023,LowSuTongTran2023,ZhaoZhouChilds2024,YuXuZhao2024,ChenXuZhaoYuan2024,FangQu2025,BeckerGalkeSalzmannLuijk2024,MizutaIkeda2025Fujii2025,MizutaKuwahara2025,BurgarthGalkeHahnvanLuijk2023}.
For bounded operators, a Trotter formula of order $p$ has local error $O(h^{p+1})$ in the operator norm, where $h$ is the time step. Even for smooth bounded potentials, the unbounded kinetic energy complicates the analysis. For splitting estimates and related work on interaction-picture unbounded cases, see, e.g.,~\cite{Somma2015,AnFangLin2021,AnFangLin2022,ChildsLengEtAl2022,JahnkeLubich2000,DescombesThalhammer2010,FangLiuSarkar2025,BornsweilFangZhang2025,FangLiuZhu2026,FangZhang2025,FangOrellanaMateo2026}.

A striking feature of Trotterization in the presence of the
Coulomb singularity is \emph{order reduction}.
Even for the hydrogen ground state, the local error has order $5/4$ for both Lie-Trotter and Strang splitting~\cite{BurgarthFacchiHahnJohnssonYuasa2024,FangWu2026}.
In fact, on this state the local order drops from the nominal $p+1$ to $5/4$ for \emph{every} finite Trotter formula of order $p\ge1$ with fixed real coefficients, regardless of its construction~\cite{FangYoon2026}.

Recent advances for the many-body Coulomb Hamiltonian $H=A+V$ give
error bounds for Lie-Trotter and Strang splitting without regularization. For every initial state in the operator domain of the Hamiltonian, these bounds guarantee global order $1/4$ at fixed time, with a prefactor proportional to $N^{4.5}$~\cite{FangWuSoffer2025,FangWu2026}.
Higher rates are possible under additional assumptions on the initial state~\cite{FangWu2026}. For the short-ranged Yukawa potential, retaining the Coulomb singularity,
Lie-Trotter splitting also has sharp one-body local order $5/4$ and a many-body global bound of order $1/4$~\cite{FangZhang2026}.

For related error analyses of evolution equations with
unbounded operators or low-regularity potentials, see,
e.g.,~\cite{BurgarthFacchiHahnJohnssonYuasa2024,
BeckerGalkeSalzmannLuijk2024,BaoMaWang2024,
BaoWang2024,BaoWang2024b,BaoWang2025}.
To estimate the cost of quantum simulation, we must track how the error constants depend on $N$. Convergence for each fixed $N$ alone does not guarantee a polynomial bound.

Another line of work focuses on quantum algorithms for chemistry
based on finite-dimensional Hamiltonians in first or second quantization, as in~\cite{AspuruGuzikDutoiLoveHead-Gordon2005,
KassalJordanLoveMohseniAspuru-Guzik2008,
BabbushWiebeMcCleanMcClainNevenChan2018,
KivlichanMcCleanWiebeGidneyAspuru-GuzikChanBabbush2018,BabbushBerryMcCleanNeven2019,SuHuangCampbell2021,SuBerryWiebeEtAl2021,BabbushHugginsBerryUngZhaoEtAlBaczewskiLee2023,LiuZhuLowLinYang2025,BerryWanBaczewskiEtAl2026,Fang2026}.
Spatial discretization estimates for many-body Coulomb systems relate the required basis size to the target accuracy~\cite{FangZhang2026Spatial,BerryTikkuSimonEtAl2026}.
There are thus two natural ways to analyze Trotterization for many-body Coulomb systems.
Let $T=Lh$ be the final time after $L$ Lie-Trotter steps.
Both approaches seem to give the same product for the same
discretizations $A_m$ and $V_m$ of $A$ and $V$.
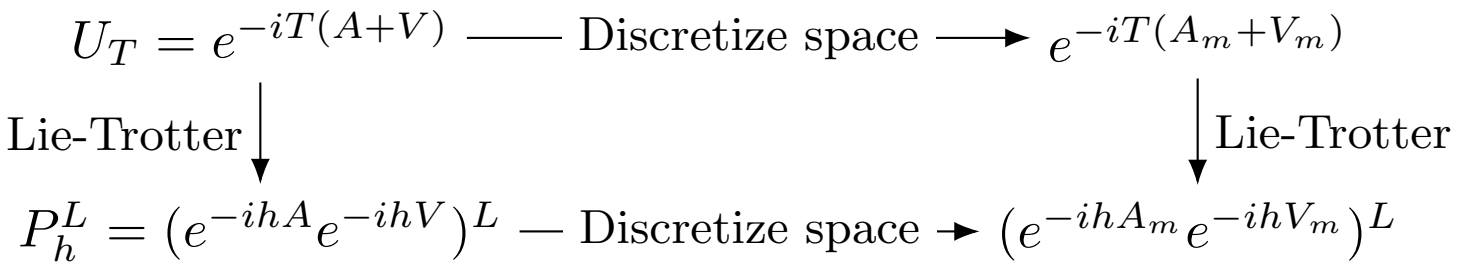
\begin{center}
\begin{tikzpicture}[>=Latex,inner sep=3pt]
  \node (exact) at (0,0) {$U_T=e^{-iT(A+V)}$};
  \node (finite) at (6.2,0) {$e^{-iT(A_m+V_m)}$};
  \node (product) at (0,-1.28) {$P_h^L=(e^{-ihA}e^{-ihV})^L$};
  \node (discrete) at (6.2,-1.28) {$(e^{-ihA_m}e^{-ihV_m})^L$};
  \draw[->] (exact) -- node[fill=white,font=\small] {Discretize space} (finite);
  \draw[->] (exact) -- node[left,font=\small] {Lie-Trotter} (product);
  \draw[->] (finite) -- node[right,font=\small] {Lie-Trotter} (discrete);
  \draw[->] (product) -- node[fill=white,font=\small] {Discretize space} (discrete);
\end{tikzpicture}
\end{center}
Why not simply discretize space first and avoid the \emph{order barrier}?
At each fixed spatial resolution, the local error is $O(h^{p+1})$ for an order-$p$ formula, but the constant grows polynomially with spatial resolution. 
A continuum analysis can exploit Kato smoothing, which
inspired both the randomized product formula supersmoothing qDRIFT and a circuit that block-encodes the time integral of the interaction-picture Hamiltonian~\cite{FangYoon2026,Fang2026}.

For Lie-Trotter splitting in the continuum, summing the local bounds over $L$ steps gives only $O(Lh^{5/4})=O(Th^{1/4})$.
For fixed $N$, $T$ and initial state, this yields a sufficient step count of $O(\eps^{-4})$.
\emph{But do the local errors really accumulate linearly?}
A sharp one-step lower bound leaves room for cancellation between steps at fixed final time~\cite{FangWu2026}.
For related studies of destructive error interference in quantum simulation,
see, e.g.,~\cite{TranChuSuEtAl2020,Layden2022,ChenXuZhaoYuan2024}.

Numerical studies of Coulomb and Yukawa dynamics suggest that
finer spatial resolution delays the onset of the finite-dimensional
rate~\cite{BurgarthFacchiHahnJohnssonYuasa2024,FangZhang2026}.
For two-body hydrogen in its internal ground state, the fitted trace-norm rates for deterministic Trotter formulas were close to $3/4$~\cite{FangYoon2026}. These observations suggest cancellation between steps but leave the global order in the continuum $L^2$ norm open.
We would like to make this observation rigorous in the many-body setting, with a bound that depends only polynomially on $N$. This leads to our main question:
\begin{center}
\emph{Can we improve the global order of Lie-Trotter splitting
beyond $1/4$ at fixed time\\
for all initial states in the domain of the many-body Coulomb Hamiltonian?}
\end{center}
We answer this question affirmatively. Our main result improves the guaranteed
global order from $1/4$ to $3/4$ while retaining the $N^{9/2}$ dependence. For every $\varphi_0\in D(H)$, we prove
\begin{equation}
  \|(P_h^L-U_T)\varphi_0\|_2
  \le C N^{9/2}(\sqrt T+T)h^{3/4}\|\varphi_0\|_{H^2},
  \quad T=Lh,\quad 0<h\le1.\notag
\end{equation}
The constant $C$ depends only on the uniform bound on the pair coefficients.
If $T\ge1$, $0<\eps\le1$ and $\|\varphi_0\|_{H^2}=O(1)$, it suffices to take $O(N^6 T^{7/3}\eps^{-4/3})$ Lie-Trotter steps to achieve $L^2$ accuracy $\eps$ (see~\cref{sec:end-to-end}).
The improved rate raises three further questions:

\medskip
\noindent\emph{(1) What mechanism governs the accumulation of local errors over $L$ steps?}
For each interacting pair, free propagation in the relative coordinate introduces a Fourier phase that depends on the number of remaining steps. Retaining these phases reduces the accumulation factor for the freely propagated leading singular terms from $L$ to $\sqrt L$, giving a bound of order $\sqrt Th^{3/4}$ (see~\cref{subsec:accumulation-ideas}).

\smallskip
\noindent\emph{(2) Can higher-order formulas improve the rate?}
For any finite Trotter formula of formal order $p\ge1$
with fixed real coefficients, we prove a matching lower
bound of order $\sqrt T\,h^{3/4}$ for every one-body
initial state $\varphi_0\in H^2(\RR^3)$ with
$\varphi_0(0)\ne0$, including the hydrogen ground state.
For each fixed nuclear mass, we construct a two-body
initial state in which the electron is in its ground
state at each nuclear position and the nucleus has
nonzero initial mean velocity.
The same lower bound holds for every such formula
on this state (see~\cref{thm:lb-atom,thm:lb-mobile}).
Thus increasing the formal order \emph{does~not}~(!)
improve on the worst-case order $3/4$ of Lie-Trotter
splitting at fixed positive time.

\smallskip
\noindent\emph{(3) For real-time dynamics, how does our
end-to-end gate bound compare with that for order-$p$
Trotter splitting after spatial discretization?}
Here we use the state-of-the-art spatial discretization estimates
in~\cite{FangZhang2026Spatial}, which explicitly track the dependence on the particle number $N$.
The second row below follows from the analysis underlying Table~2 of that work, with $\eta=N$ and the nuclear terms omitted. For $c_{ab}=1$ and the inputs in~\cref{sec:end-to-end}, the first
bound assumes that the spatial resolution chosen for the exact evolution
also suffices to approximate $P_h^L\varphi_0$ to accuracy $\eps$.
\begin{center}
\renewcommand{\arraystretch}{1.28}
\begin{tabular}{@{}lc@{}}
\hline
Order of approximation & Logical gates for real-time $L^2$ simulation \\
\hline
Lie-Trotter first, then discretize (this work)
  & $\widetilde O(N^7 T^{7/3}\eps^{-4/3})$ \\
Discretize first, then order-$p$ Trotter
  & $\widetilde O_p(N^{7+5/p} T^{2+3/(2p)}
                       \eps^{-3/2-7/(4p)})$ \\
\hline
\end{tabular}
\end{center}
Both bounds omit polylogarithmic factors, state
preparation and measurement. Under this resolution assumption, the Lie-Trotter gate bound improves the exponents of \emph{both}
$N$ and $\eps^{-1}$ for fixed $T$ and every fixed $p\ge1$. The precision exponent in the second row tends to $3/2>4/3$ as $p\to\infty$.

Bounds based on discretized operator norms can obscure cancellation between time steps. Analyzing the splitting before discretizing space lets us exploit this cancellation.
This suggests that \emph{the continuum could be an algorithmic resource}.

\section{Main Results}
We first specify the mathematical setting and the notation used in our error estimates. We then state the main results and explain the main ideas behind their proofs.

\subsection{Problem setup and main results}
\label{subsec:problem-setup}

For an integer $N\ge2$, we study a system of particles
interacting through pairwise Coulomb potentials.
The evolution satisfies
\begin{equation}\label{eq:manybody-schrodinger}
 \left\{
 \begin{aligned}
  i\partial_t\varphi(t)
  &=(-\Delta+V(x))\varphi(t)=H\varphi(t),\\
  \varphi(0)
  &=\varphi_0\in H^2(\RR^{3N}),
 \end{aligned}
 \right.
 \quad t\in\RR.
\end{equation}
Here
\begin{equation}
 x=(x_1,\ldots,x_N),
 \quad x_a\in\mathbb R^3,
\end{equation}
collects the particle positions. We separate the Hamiltonian
into its kinetic and potential parts,
\begin{equation}\label{eq:manybody-setup}
 A=-\Delta=-\sum_{a=1}^N\Delta_{x_a},
 \quad
 V(x)=\sum_{1\le a<b\le N}
      \frac{c_{ab}}{|x_a-x_b|},
 \quad
 H=A+V.
\end{equation}
The coefficients $c_{ab}$ are real and may have either sign.
We require the uniform bound
\begin{equation}\label{eq:coefficient-bound}
 |c_{ab}|\le c_0,
 \quad 1\le a<b\le N,
\end{equation}
with $c_0$ independent of $N$.

We also consider the one-body case $N=1$, with a fixed attractive Coulomb center at the origin. On
$L^2(\mathbb R^3)$, the corresponding operators are
\begin{equation}\label{eq:onebody-setup}
 A=-\Delta,
 \quad
 V(x)=-\frac{1}{|x|},
 \quad
 H=A+V,
\end{equation}
and the initial state is $\varphi_0\in H^2(\RR^3)$. We illustrate the main proof ideas in the one-body case.

In both settings, Hardy's inequality shows that $V$
is infinitesimally bounded relative to $A$.
The Kato-Rellich theorem~\cite[Theorem~X.12]{ReedSimon1975} therefore gives a self-adjoint Hamiltonian with domain $H^2(\RR^{3N})$ in the many-body case and $H^2(\RR^3)$ in the one-body case. In either case, we write
\begin{equation}\label{eq:setup-propagators}
 U_t=e^{-itH},
 \quad P_h=e^{-ihA}e^{-ihV}
\end{equation}
for the exact evolution and one Lie-Trotter splitting step, respectively. Thus $\varphi(t)=U_t\varphi_0$.
For a step size $0<h\leq 1$ and a positive integer $L$, we set $T=Lh$ and approximate the exact solution $\varphi(T)=U_h^L\varphi_0$ by $P_h^L\varphi_0$.

Throughout, $\|\cdot\|_2$ denotes the spatial $L^2$ norm on the relevant configuration space, and we use the convention
\begin{equation}
\|f\|_{H^2}=\bigl(\|Af\|_2^2+\|f\|_2^2\bigr)^{1/2},
\end{equation}
where $A$ is the corresponding kinetic-energy operator. The constants in the one-body upper error bounds are independent of $h$, $L$, $T$, and the initial state. For the many-body upper error bounds, the constants may depend on $c_0$, but are independent of $N$, $h$, $L$, $T$, and the initial state.

We first state our main result for the many-body Coulomb problem.
\begin{thm}[Many-body Coulomb upper bound]
\label{thm:coulomb-manybody}
Let $N\ge2$, and consider the many-body Hamiltonian
in \cref{eq:manybody-setup} with coefficients
satisfying \cref{eq:coefficient-bound}.
Let $U_t$ and $P_h$ be defined by
\cref{eq:setup-propagators}.
For any initial state $\varphi_0\in H^2(\RR^{3N})$,
any positive integer $L$, and any step size
$0<h\le1$, the error at time $T=Lh$ satisfies
\begin{equation}\label{eq:manybody-target}
 \|(P_h^L-U_T)\varphi_0\|_2
 \le CN^{9/2}(\sqrt T+T)h^{3/4}
 \|\varphi_0\|_{H^2}.
\end{equation}
The same bound holds for the reverse factor order
$e^{-ihV}e^{-ihA}$.
The constant $C>0$ depends only on $c_0$ and is
independent of $N$, $h$, $L$, $T$, and $\varphi_0$.
\end{thm}
For the one-body problem, we have the following bound.

\begin{thm}[One-body upper bound for Coulomb Lie-Trotter splitting]
\label{thm:coulomb-onebody}
For $N=1$, consider the one-body Coulomb
Hamiltonian in \cref{eq:onebody-setup}, and let
$U_t$ and $P_h$ be defined by
\cref{eq:setup-propagators}.
For any initial state $\varphi_0\in H^2(\RR^3)$,
any positive integer $L$, and any step size
$0<h\le1$, the Lie-Trotter error at time $T=Lh$
satisfies
\begin{equation}\label{eq:onebody-target}
 \|(P_h^L-U_h^L)\varphi_0\|_2
 \le C(\sqrt T+T)h^{3/4}\|\varphi_0\|_{H^2},
\end{equation}
where $C>0$ is independent of $h$, $L$, $T$,
and $\varphi_0$.
\end{thm}
The lower bounds apply to splittings of arbitrary fixed formal order
$p\ge1$. We write $P_{h,p}$ for a finite product of kinetic and
potential exponentials with fixed real coefficients, repeated at
every step. The number of factors and their coefficients are
independent of $h$ and $L$.

\begin{thm}[One-body lower bound]\label{thm:lb-atom}
For the Hamiltonian in \cref{eq:onebody-setup}, let
$\varphi_0\in H^2(\RR^3)$ satisfy $\varphi_0(0)\ne0$.
For each fixed splitting $P_{h,p}$ of formal order $p\ge1$ and
each $T_0>0$, the error satisfies
\begin{equation}\label{eq:lb-atom}
 \|(P_{h,p}^L-U_T)\varphi_0\|_2\ge c\sqrt T\,h^{3/4},
 \quad T=Lh\le T_0,\quad 0<h\le h_0,
\end{equation}
where $c,h_0>0$ may depend on $\varphi_0$, the splitting and $T_0$,
and are independent of $h,L,T$.
\end{thm}

\begin{thm}[Electronic ground state with a moving nucleus]
\label{thm:lb-mobile}
For the two-body atom in \cref{eq:lb-mobile-H} with fixed $m>0$, there exists a normalized initial state
$\varphi_0\in H^2(\RR^6)$ in which the electron is in its ground state at each fixed nuclear position and the nucleus has nonzero mean velocity at $t=0$.
For each fixed splitting $P_{h,p}$ of formal order $p\ge1$ and each $T_0>0$, the error satisfies
\begin{equation}\label{eq:lb-mobile}
 \|(P_{h,p}^L-U_T)\varphi_0\|_2\ge c\sqrt T\,h^{3/4},
 \quad T=Lh\le T_0,\quad 0<h\le h_0,
\end{equation}
where $c,h_0>0$ may depend on $m$, $\varphi_0$,
the splitting and $T_0$, and are independent of $h,L,T$.
\end{thm}

\subsection{Main proof ideas}\label{subsec:accumulation-ideas}
Local error representations for Lie-Trotter splitting are widely used in numerical analysis and quantum simulation (see, e.g.,~\cite{JahnkeLubich2000,DescombesThalhammer2010,Lubich2008book,LasserLubich2020,ChildsSu2019,ChildsSuTranEtAl2020,AnFangLin2021,SuHuangCampbell2021}).
For bounded operators, these representations take
several equivalent forms.
For Coulomb potentials, the commutator $[A,V]f$ need not belong to $L^2$ even when $f\in H^2$. Following the local error analysis in~\cite{FangWuSoffer2025,FangWu2026}, we use a representation of the Lie-Trotter error tailored to the Coulomb singularity. For $f\in H^2$, we have
\begin{equation}\label{eq:ideas-local-error}
 \bigl(e^{-ihA}e^{-ihV}-e^{-ihH}\bigr)f
 =-i\int_0^h
   \bigl(e^{-ihA}-e^{-i(h-s)A}\bigr)Vf\dd s
   +R_h(f),
\end{equation}
where $R_h(f)$ collects the phase and evolution remainders described in \cref{sec:onebody-localbounds}.

\paragraph{Challenges.} 
In the one-body case, the one-step Lie-Trotter error has sharp order $5/4$ for every fixed $f\in H^2(\RR^3)$ with $f(0)\ne0$, see~\cref{eq:onebody-local-asymptotics}.
Summing the $L$ local error estimates by the triangle inequality gives a global bound proportional to
\begin{equation}\label{eq:ideas-linear-accumulation}
 Lh^{5/4}=Th^{1/4},
\end{equation}
so this argument guarantees only global order $1/4$.

One may therefore consider separating the singular part from the more regular part, as in
\cite{FangWuSoffer2025,FangWu2026}.
We first illustrate this separation for the one-body problem with $A=-\Delta$ and $V(x)=-1/|x|$.
The many-body case brings additional challenges, which we discuss at the end of this subsection.
For $f\in H^2(\RR^3)$ and $0<h\le1$, we obtain
the following decomposition. The estimates under the
braces are in the $L^2$ norm, with the common factor
$\|f\|_{H^2}$ suppressed.
\begin{equation}\label{eq:ideas-singular-profile}
 \begin{aligned}
 (P_h-U_h)f
 &=-f(0)\,
   \underbrace{
       -i\int_0^h
       \bigl(e^{-ihA}-e^{-i(h-s)A}\bigr)\dd s
   }_{\displaystyle \overset{\triangle}{=}\,\Lambda_h}
   \left(\frac{1}{|x|}\right)
   +\text{remainder}\\
 &=\underbrace{
   -f(0)h^{1/2}D(x/\sqrt h)
   }_{\substack{
      \text{most singular contribution}\\
      O(h^{5/4})
   }}
   +\underbrace{
   \text{remainder}
   }_{\substack{
      \text{more regular remainder}\\
      O(h^{3/2})
   }},
 \end{aligned}
\end{equation}
where $D\in L^2(\mathbb R^3)$ is the fixed radial profile
defined by
\begin{equation}\label{eq:ideas-profile-definition}
 D=\mathcal F^{-1}\widehat D,
 \quad
 \widehat D(\xi)
 =\frac{4\pi}{(2\pi)^{3/2}}\,
   \frac{1-e^{-iq}-iqe^{-iq}}{q^2},
 \quad q=|\xi|^2.
\end{equation}
Here $\mathcal F$ is the unitary Fourier transform,
and the quotient is extended continuously at $q=0$.
The expression for $\widehat D$ follows by a direct
calculation, since both the Fourier transform of
$1/|x|$ and the Fourier multiplier of the free evolution
are explicit.

The intuition is that $1/|x|$ is singular at $x=0$,
so we isolate the value of $f$ at that point, which is why $f(0)$ appears.
Although the explicit prefactor in
\cref{eq:ideas-singular-profile} is $h^{1/2}$, the
spatial scaling contributes another factor $h^{3/4}$
to the $L^2$ norm. Thus this term still has local
order $h^{5/4}$, because
\begin{equation}\label{eq:ideas-profile-size}
 \bigl\|h^{1/2}D(x/\sqrt h)\bigr\|_{L^2_x}
 =h^{1/2}h^{3/4}\|D\|_2
 =h^{5/4}\|D\|_2.
\end{equation}
This extraction is \emph{not quite as simple as} the formula suggests, because a cutoff is needed.
The resulting cutoff error is included in the remainder and is treated in \cref{sec:onebody-localbounds}.

\emph{But this is still not enough.}
Summing the singular contributions directly still gives $Lh^{5/4}=Th^{1/4}$. Even for the more regular remainder, the same argument gives only
\begin{equation}\label{eq:ideas-linear-remainder}
 Lh^{3/2}=Th^{1/2}.
\end{equation}
Thus separating the singular contribution does not by itself give the desired global order $h^{3/4}$,
because the accumulation of the remainder also has
to be treated more carefully.

\paragraph{Accumulation Mechanism.}
Our key observation is that the leading contributions
of both terms in fact admit sublinear accumulation
in $L$ under free propagation, more precisely,
bounds with a $\sqrt L$ factor.
For the leading singular contribution, this gives
\begin{equation}\label{eq:ideas-square-root-accumulation}
 \sqrt L\,h^{5/4}
 =\sqrt{\frac{T}{h}}\,h^{5/4}
 =\sqrt T\,h^{3/4}.
\end{equation}
Thus, despite the sharp local order $h^{5/4}$, we
improve the global order from $h^{1/4}$ to $h^{3/4}$
by controlling the accumulation more carefully.
In particular, when $T=h$, there is only one step,
and $\sqrt T\,h^{3/4}=h^{5/4}$.
The improved global order therefore does \textit{not} (!) violate the local lower bound.

Now we give the high-level intuition for why the
square-root dependence on $L$ appears.
For simplicity, we discuss only the more singular term. The more regular remainder is treated within the same accumulation framework, but requires different estimates.

First, consider the telescoping identity.
Writing $f_j=U_h^j\varphi_0=U_{jh}\varphi_0$ for the exact
state at time $jh$, we have
\begin{equation}\label{eq:ideas-telescoping}
 (P_h^L-U_h^L)\varphi_0
 =\sum_{j=0}^{L-1}
   P_h^{L-1-j}(P_h-U_h)f_j.
\end{equation}
By \cref{eq:ideas-singular-profile}, the singular
contribution involves the scaled profile
$h^{1/2}D(x/\sqrt h)$.
This motivates us to consider the unitary dilation
$C_{\sqrt h}$ on $L^2(\mathbb R^3)$, defined by
\begin{equation}\label{eq:ideas-unitary-dilation}
 (C_{\sqrt h}g)(x)
 =h^{-3/4}g(x/\sqrt h).
\end{equation}
Indeed, $\|C_{\sqrt h}g\|_2=\|g\|_2$.
We use $C_{\sqrt h}$ to denote this unitary dilation,
since $U_t$ is already used for the exact evolution.
A similar unitary rescaling was also used in our
discrete superconvergence analysis
\cite{BornsweilFangZhang2025}.
With this notation, the local factor $h^{5/4}$ becomes explicit. The accumulated contribution of the most singular term in \cref{eq:ideas-singular-profile}
can therefore be written in the compact form
\begin{equation}\label{eq:ideas-accumulated-singular}
 -\sum_{j=0}^{L-1}
   f_j(0)P_h^{L-1-j}
   \bigl[h^{1/2}D(x/\sqrt h)\bigr]
 =-h^{5/4}\sum_{j=0}^{L-1}
   f_j(0)P_h^{L-1-j}C_{\sqrt h}D.
\end{equation}

So it suffices to control the profile sum
$\sum_{j=0}^{L-1}f_j(0)P_h^{L-1-j}C_{\sqrt h}D$
in \cref{eq:ideas-accumulated-singular}.
For the free contribution, our goal is to establish
a bound with a $\sqrt L$ factor, uniformly in $h$.
This is one of the main arguments in our proof;
see \cref{subsec:onebody-leading}.

To separate the free contribution from the potential correction, we introduce the partial sums under free propagation. For a sequence of local contributions $z_j$, define
\begin{equation}\label{eq:ideas-partial-sums}
 v_\ell
 =\sum_{j=0}^{\ell-1}
   e^{-i(\ell-1-j)hA}z_j,
 \quad 1\le\ell\le L.
\end{equation}
Adding and subtracting the free evolution, and then
telescoping, gives
\begin{equation}\label{eq:ideas-free-plus-correction}
 \sum_{j=0}^{L-1}P_h^{L-1-j}z_j
 =\underbrace{v_L}_{\text{free propagation}}
 +\underbrace{
 \sum_{\ell=1}^{L-1}
 P_h^{L-1-\ell}(P_h-e^{-ihA})v_\ell
 }_{\text{potential correction}}.
\end{equation}
Since
$P_h-e^{-ihA}=e^{-ihA}(e^{-ihV}-I)$ and
$|e^{-ihV(x)}-1|\le h/r$, where $r=|x|$, unitarity yields
\begin{equation}\label{eq:ideas-propagation-bound}
 \left\|\sum_{j=0}^{L-1}P_h^{L-1-j}z_j\right\|_2
 \le
 \|v_L\|_2
 +h\sum_{\ell=1}^{L-1}\|v_\ell/r\|_2.
\end{equation}
This common accumulation framework underlies the
analysis of both the leading singular contribution
and the higher-order remainders in the one-body case.
We gain a factor $h$ at the expense of losing one
factor of $r$, through the singular weight $1/r$.
\emph{Its estimate is therefore not straightforward.}
We will return to this weighted estimate after
explaining the free contribution.

For the leading profile sum, take
$z_j=f_j(0)C_{\sqrt h}D$.
The free estimate we seek is
\begin{equation}\label{eq:ideas-free-profile}
 \|v_L\|_2
 = \left\|
 \sum_{j=0}^{L-1}
 f_j(0)e^{-i(L-1-j)hA}C_{\sqrt h}D
 \right\|_2
 \lesssim
 \left(\sum_{j=0}^{L-1}|f_j(0)|^2\right)^{1/2}
 \le
 \sqrt L\max_{0\le j<L}|f_j(0)|.
\end{equation}
\paragraph{Continuous intuition.}
Here, as an intuition, let us consider the
oversimplification that $f_j(0)$ is constant.
\emph{This is only for easier demonstration, where the proof does not assume that these coefficients
are constant.}
After suppressing the common scalar coefficient
and reindexing, the free sum becomes
$\sum_{m=0}^{L-1}e^{-imhA}C_{\sqrt h}D$.
Viewing this formally as a Riemann sum leads to
the continuous analogue
\begin{equation}\label{eq:ideas-continuous-model}
 \mathcal I_h(T)
 \overset{\triangle}{=}
 \frac1h\int_0^T e^{-isA}C_{\sqrt h}D\dd s,
 \quad T=Lh.
\end{equation}
This continuous intuition illustrates the
accumulation mechanism; the discrete estimate
is proved in \cref{subsec:onebody-leading},
using \cref{eq:onebody-periodweight}.
All we need to show for this continuous analogue is
$\|\mathcal I_h(T)\|_2\lesssim\sqrt L$.
In other words, its squared $L^2$ norm should be
bounded by $CL$.

The Fourier transform of the dilated profile is
$\widehat{C_{\sqrt h}D}(\xi)
=h^{3/4}\widehat D(\sqrt h\,\xi)$.
By Parseval's identity in space and the radiality
of $\widehat D$,
\begin{equation}\label{eq:ideas-continuous-plancherel}
 \begin{aligned}
 \|\mathcal I_h(T)\|_2^2
 =\|\widehat{\mathcal I_h(T)}\|_{L^2_\xi}^2
 &=h^{-1/2}
 \int_{\RR^3}
 |\widehat D(\sqrt h\,\xi)|^2
 \left|\int_0^T e^{-is|\xi|^2}\dd s\right|^2
 \dd\xi\\
 &=
 \frac{2\pi}{h}
 \int_0^\infty
 \underbrace{
   \sqrt{hq}\,
   |\widehat D(\sqrt{hq})|^2
 }_{\displaystyle\le C}
 \left|\int_0^T e^{-isq}\dd s\right|^2
 \dd q,
 \end{aligned}
\end{equation}
where in the last equality, we use polar coordinates and set $q=|\xi|^2$. After angular integration, the radial measure becomes $2\pi\sqrt q\,\dd q$. Here $\widehat D(\sqrt{hq})$ denotes the value of the radial profile at radius $\sqrt{hq}$.

The factor $\sqrt{hq}\,|\widehat D(\sqrt{hq})|^2$
is uniformly bounded, since the explicit formula in
\cref{eq:ideas-profile-definition} shows that
$\widehat D$ is bounded near the origin and is
$O(|\xi|^{-2})$ at infinity. Therefore,
\begin{equation}\label{eq:ideas-spectral-density}
 \sqrt{hq}\,|\widehat D(\sqrt{hq})|^2
 \le C
 \begin{cases}
  (hq)^{1/2},&0\le hq\le1,\\
  (hq)^{-3/2},&hq\ge1
 \end{cases}
 \le C.
\end{equation}
Both regimes are bounded.
The crucial point is that the factor
$\sqrt{hq}\,|\widehat D(\sqrt{hq})|^2$
is \emph{bounded independently of $h$ and $q$}.

It remains to estimate
$\int_0^\infty
 \left|\int_0^T e^{-isq}\dd s\right|^2\dd q$
in \cref{eq:ideas-continuous-plancherel}.
Notice that $\int_0^T e^{-isq}\dd s$ is, up to
the normalization factor $\sqrt{2\pi}$, the one-dimensional Fourier transform of
$\mathbf 1_{[0,T]}$.
Parseval's identity in the time variable therefore gives
\begin{equation}\label{eq:ideas-time-plancherel}
 \int_{\RR}
 \left|\int_0^T e^{-isq}\dd s\right|^2\dd q
 =2\pi\|\mathbf 1_{[0,T]}\|_{L^2(\RR)}^2
 =2\pi T.
\end{equation}
After squaring and integrating in $q$, the time
factor is \emph{linear in $T$}!
Substituting the uniform bound on
$\sqrt{hq}\,|\widehat D(\sqrt{hq})|^2$
from \cref{eq:ideas-spectral-density} into
\cref{eq:ideas-continuous-plancherel}, and enlarging
the remaining integral from $[0,\infty)$ to $\RR$,
we obtain
\begin{equation}\label{eq:ideas-continuous-sqrt}
 \|\mathcal I_h(T)\|_2^2
 \lesssim
 \frac1h
 \underbrace{
 \int_{\RR}
 \left|\int_0^T e^{-isq}\dd s\right|^2\dd q
 }_{\displaystyle =\,2\pi T}
 \lesssim \frac{T}{h}=L.
\end{equation}
Thus, $\|\mathcal I_h(T)\|_2\lesssim\sqrt L$.
This continuous analogue illustrates the square-root
dependence on $L$ for the free contribution.
Retaining free propagation allows us to control the
squared norm by a quantity that grows at most
linearly in time.

To control the full profile sum, we return to the potential correction in \cref{eq:ideas-propagation-bound}. It involves the weighted partial sums $\|v_\ell/r\|_2$, which
\emph{require a separate estimate}. The Coulomb weight transforms
under dilation according to
\begin{equation}
 r^{-1}C_{\sqrt h}=h^{-1/2}C_{\sqrt h}r^{-1}.
\end{equation}
Thus the weight contributes a factor of $h^{-1/2}$ in the $L^2$ norm.
For the leading profile, unitarity of the dilation and \cref{eq:onebody-profileweight} therefore give
\begin{equation}\label{eq:ideas-weighted-profile}
 \|v_\ell/r\|_2
 \lesssim
 h^{-1/2}\max_{0\le j<L}|f_j(0)|,
 \quad 1\le\ell\le L.
\end{equation}
The bound is uniform in $\ell$. It follows from the
time-integrated point-source representation of $D$ and the
integrable weighted kernel in \cref{eq:onebody-kernel}. Summing with the
factor $h$ from \cref{eq:ideas-propagation-bound} yields
\begin{equation}
 h\sum_{\ell=1}^{L-1}\|v_\ell/r\|_2
 \lesssim \sqrt h\,L\max_{0\le j<L}|f_j(0)|.
\end{equation}
The resulting correction bound is \emph{linear in $L$}, with the additional factor $\sqrt h$.

Combining the free and correction estimates in
\cref{lem:onebody-free-profile,lem:onebody-profile-correction} gives \cref{lem:onebody-profile}. Restoring the local factor $h^{5/4}$ and using the uniform coefficient bound in \cref{eq:onebody-origin}, we bound the accumulated singular contribution in \cref{eq:onebody-leadingrate} by
\begin{equation}
 C(\sqrt T+T)h^{3/4}\|\varphi_0\|_{H^2}.
\end{equation}
The continuous argument for the free contribution is related to Kato smoothing. For applications of smoothing estimates to Schr\"odinger dynamics with singular potentials, see, e.g.,~\cite{FangZhang2026,FangYoon2026,Fang2026}

\paragraph{The higher-order remainder.}
Removing the leading singular term improves the local order from $h^{5/4}$ to $h^{3/2}$. But this is \emph{still not enough}. As \cref{eq:ideas-linear-remainder}
shows, direct summation gives only $Th^{1/2}$, short of the desired global order $h^{3/4}$.

The local decomposition in \cref{eq:onebody-remparts} separates the phase and evolution remainder $R_h(f)$, the regular term left
after extracting the value at the singularity, and the cutoff error. The cutoff ensures the required spatial regularity of the second term. Removing the Dirac delta contribution alone would not suffice. As shown in \cref{sec:onebody-localbounds}, the first two terms have local order $h^{3/2}$ and the cutoff error has order $h^2$.

To estimate the propagated sum, we combine these three terms and \emph{reorganize} their sum
as in \cref{eq:onebody-three}. This gives a potential phase remainder, a regular source, and a point source whose coefficient contains the increment $(U_sf_j)(0)-f_j(0)$ during each step.

We work in the original variables, reserving the unitary rescaling
for the leading profile. For each contribution, let $z_j$ denote
its value at the exact state $f_j$ and let $v_\ell$ be the free
partial sum in \cref{eq:ideas-partial-sums}. The two quantities
to control in \cref{eq:ideas-propagation-bound} are
\begin{equation}
 \|v_L\|_2
 \quad\text{and}\quad
 \|v_\ell/r\|_2,\quad 1\le\ell<L.
\end{equation}
For the free sum, we use the spatial or temporal structure
of each contribution to avoid summing the individual norms.
\begin{itemize}
 \setlength{\itemsep}{2pt}
 \setlength{\parskip}{0pt}
\item[$\bullet$] \emph{Phase remainder.}
In the expansion of $\|v_L\|_2^2$, we use unitarity for nearby steps and the free Schr\"odinger dispersive estimate for widely separated steps (see~\cref{eq:onebody-first-quadratic}).
 \item[$\bullet$] \emph{Regular source.}
 We apply the dual weighted Kato smoothing estimate
 in \cref{eq:onebody-dual-smooth}.
\item[$\bullet$] \emph{Point source.}
 To control the increments $(U_sf_j)(0)-f_j(0)$,
 we use the fractional time regularity of the
 solution at the origin
 (see~\cref{eq:onebody-time,eq:onebody-origin-trace}).
\end{itemize}
Weighted free-propagation estimates and point-source kernel bounds
control the potential corrections. Although the three contributions
require different estimates, the passage from short to long times
is the same. Applying \cref{eq:ideas-propagation-bound}, proved in
\cref{lem:onebody-propagation}, to each contribution separately
gives \cref{lem:onebody-remainder}.

\paragraph{The many-body case.}
\cref{eq:manybody-accumulation-table} summarizes
the many-body bounds for the leading singular
contribution and the three pairwise remainders
after summation over all particle pairs.

\begin{table}[!htbp]
\captionsetup{font=small,skip=5pt,position=bottom}
\renewcommand{\arraystretch}{1.08}
\centering
\small
\begin{tabular}{lcc}
\hline
Contribution & Free sum & Weighted correction\\
\hline
Leading singular term~\cref{eq:manybody-local-decomposition}
 & $N^{1/2}\sqrt T\,h^{3/4}$
 & $N^{3/2}Th^{3/4}$\\
First remainder~\cref{eq:manybody-phase-remainder}
 & $N^{5/4}\sqrt T\,h^{5/6}$
 & $N^{3/2}Th(1+\log L)$\\
Second remainder~\cref{eq:manybody-regular-remainder}
 & $N^2\sqrt T\,h$
 & $N^2Th(1+\log L)$\\
Third remainder~\cref{eq:manybody-point-remainder}
 & $N^2\sqrt T\,h$
 & $N^3Th$\\
\hline
\end{tabular}
\caption{
Bounds for the accumulated leading singular
contribution and the three pairwise remainders
for $T=Lh\le1$, after summation over all particle
pairs.
Each entry is multiplied by
$C(c_0)\bigl(\|H\varphi_0\|_2
+N^3\|\varphi_0\|_2\bigr)$.
The two columns correspond to the free sum and
the potential correction in
\cref{eq:manybody-propagate}.}
\label{eq:manybody-accumulation-table}
\end{table}
The extension to the many-body case is \emph{not straightforward}.
The first difficulty arises in \cref{eq:ideas-singular-profile}. In place of the single singularity $1/|x|$, we must extract the
contribution of $1/|x_a-x_b|$ for each pair. The scalar $f(0)$ is replaced by the restriction of $f$ to $x_a=x_b$, which depends on the remaining coordinates.

The additional difficulty is controlling the
other pair interactions.
We include the interactions between particles
outside the selected pair in a unitary comparison
operator acting only on the remaining coordinates.
Its unitarity allows us to use only the $L^2$
norm of the restricted coefficient while retaining
free propagation in the relative coordinate.
This avoids applying Hardy's inequality to that
coefficient: under our $H^2$ assumption, the
Sobolev trace theorem gives only $H^{1/2}$
regularity in the remaining coordinates, which
does not guarantee the required first derivatives
in $L^2$.

\par\noindent
\begin{minipage}{\linewidth}
\setlength{\parindent}{1.5em}
It is \emph{not clear} from the continuous intuition alone how
the estimates depend on $N$, or even whether this dependence
can be bounded polynomially after summation over all pairs. A central part of the
many-body analysis in
\cref{subsec:manybody-preliminaries,subsec:manybody-proof} is to
control all pair interactions with explicit polynomial dependence
on $N$. \cref{fig:coulomb-upper-roadmap} shows which parts of the
one-body argument carry over and which require additional estimates.

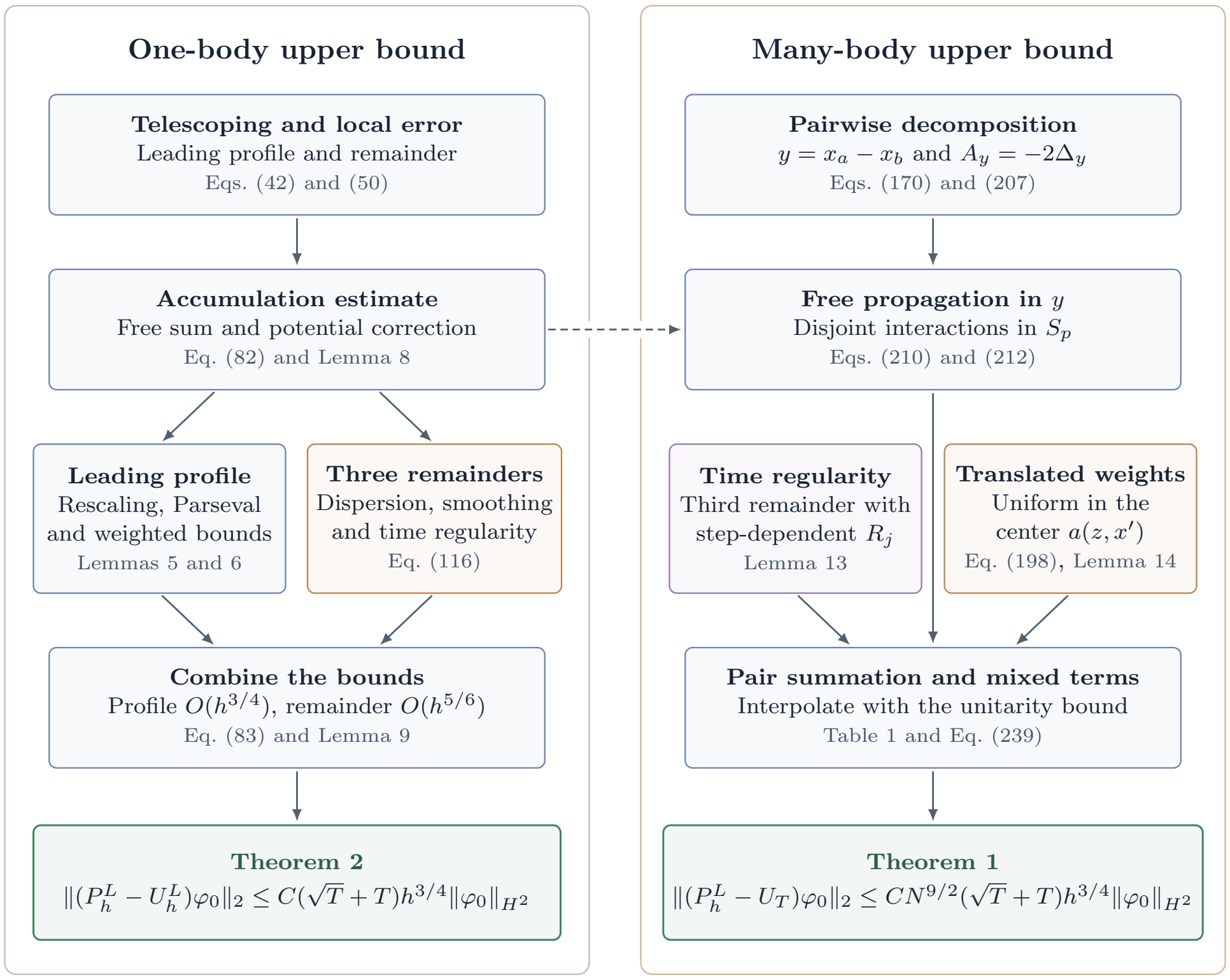
\begin{figure}[H]
\hypersetup{hidelinks}%

\definecolor{cmInk}{HTML}{162334}
\definecolor{cmRef}{HTML}{445469}
\definecolor{cmLine}{HTML}{4E6171}
\definecolor{cmBlue}{HTML}{516E9D}
\definecolor{cmGold}{HTML}{AC7133}
\definecolor{cmGreen}{HTML}{40815B}
\definecolor{cmViolet}{HTML}{826099}

\newcommand{\cmHeading}[1]{{\bfseries #1}}
\newcommand{\cmRef}[1]{{\fontsize{7}{9}\selectfont\color{cmRef}\cref{#1}}}
\newcommand{\cmResult}[1]{{\color{cmGreen!72!black}\bfseries\cref{#1}}}

\centering
\begin{adjustbox}{max width=0.84\linewidth}
\begin{tikzpicture}[
    x=1pt,y=-1pt,
    cmframe/.style={rounded corners=4pt,line width=.5pt},
    cmtitle/.style={font=\fontsize{10}{12}\selectfont\bfseries,
      inner sep=0pt,text=cmInk},
    cmnode/.style={rectangle,rounded corners=2.6pt,align=center,
      draw=cmBlue!85,fill=cmBlue!4,line width=.5pt,text=cmInk,
      font=\fontsize{8}{10}\selectfont,
      inner xsep=3pt,inner ysep=3.5pt,outer sep=0pt,
      minimum width=173pt,minimum height=42pt},
    cmhalf/.style={cmnode,minimum width=88pt,minimum height=52pt},
    cmwarm/.style={draw=cmGold!88,fill=cmGold!5},
    cmaux/.style={draw=cmViolet!85,fill=cmViolet!5},
    cmend/.style={cmnode,draw=cmGreen,fill=cmGreen!7,
      minimum width=184pt,minimum height=40pt,line width=.65pt},
    cmarrow/.style={-{Latex[length=4.3pt,width=3.55pt]},line width=.62pt,
      draw=cmLine,shorten <=1.2pt,shorten >=1.3pt,line join=round},
    cmbridge/.style={cmarrow,preaction={draw=white,line width=6pt,-}},
    cmreuse/.style={cmbridge,dash pattern=on 2.6pt off 1.65pt}
]

\draw[cmframe,cmBlue!45] (-102,0) rectangle (102,338);
\draw[cmframe,cmGold!52] (120,0) rectangle (324,338);

\node[cmtitle] at (0,16) {One-body upper bound};
\node[cmtitle] at (222,16) {Many-body upper bound};

\node[cmnode] (local) at (0,52)
  {\cmHeading{Telescoping and local error}\\
   Leading profile and remainder\\
   \cmRef{eq:onebody-tel,eq:onebody-remparts}};

\node[cmnode] (prop) at (0,113)
  {\cmHeading{Accumulation estimate}\\
   Free sum and potential correction\\
   \cmRef{eq:sums,lem:onebody-propagation}};

\node[cmhalf] (profile) at (-48,179)
  {\cmHeading{Leading profile}\\
   Rescaling, Parseval\\
   and weighted bounds\\
   \cmRef{lem:onebody-free-profile,lem:onebody-profile-correction}};

\node[cmhalf,cmwarm] (rem) at (48,179)
  {\cmHeading{Three remainders}\\
   Dispersion, smoothing\\
   and time regularity\\
   \cmRef{eq:onebody-three}};

\node[cmnode] (join) at (0,245)
  {\cmHeading{Combine the bounds}\\
   Profile $O(h^{3/4})$, remainder $O(h^{5/6})$\\
   \cmRef{eq:onebody-leadingrate,lem:onebody-remainder}};

\node[cmend] (one) at (0,306)
  {\cmResult{thm:coulomb-onebody}\\[2pt]
   $\|(P_h^L-U_h^L)\varphi_0\|_2
   \le C(\sqrt T+T)h^{3/4}\|\varphi_0\|_{H^2}$};

\node[cmnode] (pairs) at (222,52)
  {\cmHeading{Pairwise decomposition}\\
   $y=x_a-x_b$ and $A_y=-2\Delta_y$\\
   \cmRef{eq:manybody-coordinates,eq:manybody-local-decomposition}};

\node[cmnode] (compare) at (222,113)
  {\cmHeading{Free propagation in $y$}\\
   Disjoint interactions in $S_p$\\
   \cmRef{eq:manybody-comparison,eq:manybody-propagate}};

\node[cmhalf,cmaux] (time) at (174,179)
  {\cmHeading{Time regularity}\\
   Third remainder with\\
   step-dependent $R_j$\\
   \cmRef{lem:manybody-temporal}};

\node[cmhalf,cmwarm] (weight) at (270,179)
  {\cmHeading{Translated weights}\\
   Uniform in the\\
   center $a(z,x')$\\
   \cmRef{eq:manybody-fixedtime}, \cmRef{lem:manybody-centers}};

\node[cmnode] (sum) at (222,245)
  {\cmHeading{Pair summation and mixed terms}\\
   Interpolate with the unitarity bound\\
   \cmRef{eq:manybody-accumulation-table,eq:manybody-unitarity-interpolation}};

\node[cmend] (many) at (222,306)
  {\cmResult{thm:coulomb-manybody}\\[2pt]
   $\|(P_h^L-U_T)\varphi_0\|_2
   \le CN^{9/2}(\sqrt T+T)h^{3/4}\|\varphi_0\|_{H^2}$};

\draw[cmarrow] (local.south) -- (prop.north);
\draw[cmarrow] (pairs.south) -- (compare.north);
\draw[cmreuse] (prop.east) -- (compare.west);

\draw[cmarrow] ([xshift=-28pt]prop.south) -- (profile.north);
\draw[cmarrow] ([xshift= 28pt]prop.south) -- (rem.north);
\draw[cmarrow] (profile.south) -- ([xshift=-28pt]join.north);
\draw[cmarrow] (rem.south) -- ([xshift=28pt]join.north);
\draw[cmarrow] (join.south) -- (one.north);

\draw[cmarrow] (compare.south) -- (sum.north);
\draw[cmarrow] (time.south) -- ([xshift=-28pt]sum.north);
\draw[cmarrow] (weight.south) -- ([xshift=28pt]sum.north);
\draw[cmarrow] (sum.south) -- (many.north);

\end{tikzpicture}
\end{adjustbox}

\caption{Upper bounds for Lie-Trotter splitting. The dashed arrow shows where the many-body proof reuses the one-body telescoping
argument. \cref{subsec:manybody-preliminaries} extends the estimates to $L^2_{z,x'}$-valued coefficients. The intermediate orders are
for fixed $T$. For $T>1$, both proofs iterate the short-time bounds.}
\label{fig:coulomb-upper-roadmap}
\end{figure}

\end{minipage}
\par

\section{One-body upper bound for Coulomb Trotter splitting}

In this section we prove \cref{thm:coulomb-onebody}
for the one-body Hamiltonian in
\cref{eq:onebody-setup}.
We use the notation from \cref{subsec:problem-setup}.
We first estimate the singular contribution after $L$
steps and then show that, at fixed $T$, the
accumulated remainder is of higher order in $h$.

Both estimates rely on uniform-in-time control of the $H^2$ norm of the exact solution. Recall that Hardy's inequality in three dimensions~\cite[Eqs.~(43)--(44)]{FangWuSoffer2025} gives
\begin{equation}\label{eq:onebody-hardy}
 \left\|\frac{g}{|x|}\right\|_2\le2\|\nabla g\|_2,
 \quad g\in H^1(\RR^3).
\end{equation}
For $f\in H^2(\RR^3)$, we combine this bound with $\|\nabla f\|_2^2\le\|f\|_2\|\Delta f\|_2$ and Young's inequality to obtain, for each $\varepsilon>0$,
\begin{equation} \label{eq:onebody-relative-bound}
 \|Vf\|_2\le2\|\nabla f\|_2
 \le\varepsilon\|\Delta f\|_2+C_\varepsilon\|f\|_2.
\end{equation}
Since $H$ is self-adjoint with domain $H^2(\RR^3)$,
$U_t$ preserves this domain and commutes with $H$ on it. 
Applying \cref{eq:onebody-relative-bound} to $U_tf$ with $\varepsilon=1/2$ and using unitarity, we have
\begin{equation}
 \|\Delta U_tf\|_2
 \le \|Hf\|_2+\|VU_tf\|_2
 \le \|Hf\|_2+\tfrac12\|\Delta U_tf\|_2+C\|f\|_2.
\end{equation}
Absorbing the term $\|\Delta U_tf\|_2/2$, we obtain
\begin{equation}\label{eq:onebody-stability}
 \sup_{t\in\mathbb R}\|U_tf\|_{H^2}
 \lesssim\|Hf\|_2+\|f\|_2
 \lesssim\|f\|_{H^2}.
\end{equation}
For the uniform $H^2$ bound, see also~\cite[Lemma~5]{FangWuSoffer2025}.
Together with the Sobolev embedding in \cref{eq:onebody-sobolev}, this estimate controls $(U_t f)(0)$ uniformly in $t$.
We write $X\lesssim Y$ if $X\le CY$ for a constant $C$ independent of $h$, $L$, $T$, and $\varphi_0$. The constant may change from one estimate to the next.

\subsection{The leading singular contribution}
\label{subsec:onebody-leading}
Fix $\chi\in C_c^\infty(\mathbb{R}^3)$ equal to one near the origin and write $r=|x|$.
For a one-step input $f\in H^2(\mathbb{R}^3)$, decompose $Vf=g_s+g_f$, where
\begin{equation}
 g_s=-f(0)\frac{\chi}{r},\quad
 g_f=-\frac{f-f(0)\chi}{r}.
\end{equation}
The singular part $g_s$ has the fixed spatial profile $\chi/r$ and coefficient
$-f(0)$. In the regular part $g_f$, the numerator vanishes at the origin.
We write the one-step error and the exact state at time $jh$ as
\begin{equation}
 E_h=P_h-U_h,\quad f_j=U_h^j\varphi_0=U_{jh}\varphi_0.
\end{equation}
Telescoping the two products gives
\begin{equation}\label{eq:onebody-tel}
 (P_h^L-U_h^L)\varphi_0
 =\sum_{j=0}^{L-1}P_h^{L-1-j}E_h f_j.
\end{equation}
For the factor order $P_h=e^{-ihA}e^{-ihV}$, Duhamel's formula gives
the local error decomposition
\begin{equation}\label{eq:onebody-local}
 \Lambda_h=-i\int_0^h(e^{-ihA}-e^{-i(h-s)A})\dd s,\quad
 E_h f=\Lambda_h(Vf)+R_h(f).
\end{equation}
The estimates in \cite[Lemma~35]{FangWu2026} control the phase and
evolution remainders in $R_h(f)$. By linearity, we can apply $\Lambda_h$ separately to $g_s$ and $g_f$. For the singular part we use the unitary dilation on $L^2(\mathbb R^3)$ given by
\begin{equation}\label{eq:onebody-dilation}
 (C_{\sqrt h}u)(x)=h^{-3/4}u(x/\sqrt h).
\end{equation}
The change of variables $x=\sqrt h\,y$ shows that this dilation preserves the $L^2$ norm.
We use the unitary Fourier transform on $L^2(\RR^3)$,
given for $f\in L^1(\RR^3)\cap L^2(\RR^3)$ by
\begin{equation}
    \widehat f(\xi)
    =(2\pi)^{-3/2}
    \int_{\mathbb R^3}e^{-ix\cdot\xi}f(x)\,dx.
\end{equation}
Define the fixed radial profile $D$ by
\begin{equation}\label{eq:onebody-profile}
 \widehat D(\xi)=\frac{4\pi}{(2\pi)^{3/2}}\,
 \frac{1-e^{-iq}-iqe^{-iq}}{q^2},\quad q=|\xi|^2 .
\end{equation}
The quotient is bounded at zero and $O(q^{-1})$ at infinity, so $D\in L^2$.
The Fourier transform of $1/r$ is
\begin{equation}
 \widehat{1/r}(\xi)=4\pi(2\pi)^{-3/2}/q.
\end{equation}
Integrating in \cref{eq:onebody-local} gives the first identity below in the sense of tempered distributions. The second follows by taking the Fourier transform of the dilated profile.
\begin{equation}
 \widehat{\Lambda_h(1/r)}(\xi)=h^2\widehat D(\sqrt h\,\xi),
 \quad
 \widehat{C_{\sqrt h}D}(\xi)=h^{3/4}\widehat D(\sqrt h\,\xi).
\end{equation}
Comparing these expressions and using unitarity, we obtain
\begin{equation}
 \Lambda_h(1/r)=h^{5/4}C_{\sqrt h}D,\quad
 \|\Lambda_h(1/r)\|_2=h^{5/4}\|D\|_2.
\end{equation}
Writing $\chi/r$ as the sum of $1/r$ and $(\chi-1)/r$ gives the exact one-step decomposition
\begin{equation}\label{eq:onebody-remparts}
 E_h f=-f(0)h^{5/4}C_{\sqrt h}D
      +R_h(f)+\Lambda_h g_f-f(0)\Lambda_h((\chi-1)/r).
\end{equation}
In \cref{sec:onebody-localbounds} we first bound the one-step remainder, then estimate its propagated sum.
The first term contributes $-h^{5/4}S_{L,h}$ to the telescoping sum, where
\begin{equation}\label{eq:sing_profile}
 S_{L,h}=\sum_{j=0}^{L-1}f_j(0)P_h^{L-1-j}C_{\sqrt h}D .
\end{equation}
Here the input at step $j$ is $f=f_j$, so $f_j(0)=(U_{jh}\varphi_0)(0)$.
By the Sobolev embedding
$H^2(\RR^3)\hookrightarrow L^\infty(\RR^3)$
(see~\cite[Eq.~(122)]{FangWuSoffer2025}),
each $f\in H^2(\RR^3)$ has a continuous representative
satisfying
\begin{equation}\label{eq:onebody-sobolev}
    |f(0)|\le\|f\|_\infty\lesssim\|f\|_{H^2}.
\end{equation}
Combining this estimate with \cref{eq:onebody-stability} gives
\begin{equation}\label{eq:onebody-origin}
 \max_{0\le j<L}|f_j(0)|
 \le\max_{0\le j<L}\|U_{jh}\varphi_0\|_\infty
 \lesssim\sup_{t\in\mathbb{R}}\|U_t\varphi_0\|_{H^2}
 \lesssim\|\varphi_0\|_{H^2}.
\end{equation}

A direct application of the triangle inequality would give only
\begin{equation}
 h^{5/4}\|S_{L,h}\|_2\le Th^{1/4}\|D\|_2\max_j|f_j(0)|.
\end{equation}
To gain the additional power of $h$, we retain the free phases in the sum and estimate the potential correction separately. In the rescaled variables, we denote the free step and the splitting step, respectively, by
\begin{equation}
 R_0=e^{-iA},\quad R_{\sqrt h}=e^{-iA}e^{-i\sqrt h V}.
\end{equation}
\begin{lemma}[Free propagation]
\label[lemma]{lem:onebody-free-profile}
Let $D$ be the profile defined in
\cref{eq:onebody-profile}, and let $f_j=U_{jh}\varphi_0$
be as above. Then
\begin{equation}\label{eq:onebody-freeclaim}
 \norm{\sum_{j=0}^{L-1}
 f_j(0)e^{-i(L-1-j)A}D}_2
 \le C\sqrt L\max_{0\le j<L}|f_j(0)|.
\end{equation}
The constant $C$ depends only on $D$ and is
independent of $L$ and the coefficients.
\end{lemma}

\begin{proof}
Write $a_j=f_j(0)$ for the scalar coefficients
in the calculation.
Each free step has multiplier $e^{-i|\xi|^2}$, and $\widehat D$ is independent of $j$. Hence
\begin{equation}
 \mathcal F\!\left(\sum_{j=0}^{L-1}a_j e^{-i(L-1-j)A}D\right)(\xi)
 =\widehat D(\xi)\sum_{j=0}^{L-1}a_j e^{-i(L-1-j)|\xi|^2}.
\end{equation}
Since $\widehat D$ is radial, spherical integration contributes
$4\pi\rho^2\dd\rho$, where $\rho=|\xi|$. Substituting $u=\rho^2$ gives
$4\pi\rho^2\dd\rho=2\pi\sqrt u\dd u$. Plancherel's identity thus gives
\begin{equation}
 \norm{\sum_{j=0}^{L-1}a_j e^{-i(L-1-j)A}D}_2^2
 =2\pi\int_0^\infty
   \abs{\sum_{j=0}^{L-1}a_j e^{-i(L-1-j)u}}^2
   |\widehat D(\sqrt u)|^2\sqrt u\dd u .
\end{equation}
Here $\widehat D(\sqrt u)$ denotes the value of the radial function $\widehat D$ at radius $\sqrt u$.
Since $L-1-j$ is an integer, each phase factor is
$2\pi$-periodic. We therefore split $[0,\infty)$ into intervals of length $2\pi$ and write
\begin{equation}
 u=\widetilde u+2\pi k,
 \quad 0\le\widetilde u<2\pi,
 \quad k=0,1,2,\ldots.
\end{equation}
By periodicity, the oscillatory sum is unchanged under this translation, so only the radial weight depends on $k$. Applying Tonelli's theorem to the nonnegative integrand, we can therefore write the squared norm as
\begin{equation}
 2\pi\int_0^{2\pi}
   \abs{\sum_{j=0}^{L-1}a_j e^{-i(L-1-j)\widetilde u}}^2
   \left(\sum_{k=0}^\infty
      \big|\widehat D(\sqrt{\widetilde u+2\pi k})\big|^2
      \sqrt{\widetilde u+2\pi k}\right)\dd\widetilde u .
\end{equation}
To deduce the free estimate, we use the uniform bound
\begin{equation}\label{eq:onebody-periodweight}
 \sup_{0\le\widetilde u<2\pi}
 \sum_{k=0}^\infty
   \big|\widehat D(\sqrt{\widetilde u+2\pi k})\big|^2
   \sqrt{\widetilde u+2\pi k}<\infty .
\end{equation}
Assuming this bound, we may replace the weight by its supremum in the
preceding integral. Orthogonality of the integer Fourier modes then gives
\begin{equation}
 \int_0^{2\pi}\abs{\sum_{j=0}^{L-1}a_j e^{-i(L-1-j)\widetilde u}}^2
   \dd\widetilde u=2\pi\sum_{j=0}^{L-1}|a_j|^2 .
\end{equation}
Thus the squared norm is bounded by $C\sum_j|a_j|^2$.
Since $\sum_j|a_j|^2\le L\max_j|a_j|^2$, taking square roots yields
\cref{eq:onebody-freeclaim} once the weight bound is established.

It remains to justify the weight bound. For the $k=0$ term,
the numerator in \cref{eq:onebody-profile} vanishes at zero and has
derivative $-ue^{-iu}$, so
\begin{equation}
 \frac{1-e^{-iu}-iue^{-iu}}{u^2}
 =-\frac{1}{u^2}\int_0^u s e^{-is}\dd s
 =-\int_0^1 t e^{-iut}\dd t .
\end{equation}
The quotient has modulus at most $1/2$ and limit $-1/2$ at zero.
The first term of the weight is therefore bounded by $C\sqrt{2\pi}$.
For the remaining terms, the profile formula gives
\begin{equation}
 |\widehat D(\sqrt u)|\lesssim\frac{2+u}{u^2}\lesssim u^{-1},
 \quad u=\widetilde u+2\pi k,\quad k\ge1.
\end{equation}
Thus the tail of the weight satisfies
\begin{equation}
 \sum_{k=1}^\infty
   \big|\widehat D(\sqrt{\widetilde u+2\pi k})\big|^2
       \sqrt{\widetilde u+2\pi k}
 \lesssim\sum_{k=1}^\infty(2\pi k)^{-3/2}<\infty .
\end{equation}
These two bounds prove \cref{eq:onebody-periodweight} uniformly in $\widetilde u$,
which completes the free estimate.
\end{proof}

\begin{lemma}[Potential correction]
\label[lemma]{lem:onebody-profile-correction}
Let $D$ be the profile defined in
\cref{eq:onebody-profile}, and let $f_j=U_{jh}\varphi_0$
be as above. Then
\begin{equation}\label{eq:onebody-correctionclaim}
 \norm{\sum_{j=0}^{L-1}
 f_j(0)(R_{\sqrt h}^{L-1-j}-R_0^{L-1-j})D}_2
 \le C\sqrt h\,L\max_{0\le j<L}|f_j(0)|.
\end{equation}
The constant $C$ is independent of $h$, $L$,
and the coefficients.
\end{lemma}

\begin{proof}
Write $a_j=f_j(0)$ for the scalar coefficients
in the calculation.
For fixed $j$, insert the one-step difference at each of the $L-1-j$
steps following $j$. Telescoping gives
\begin{equation}
 R_{\sqrt h}^{\,L-1-j}-R_0^{L-1-j}
 =\sum_{\ell=j+1}^{L-1}
     R_{\sqrt h}^{\,L-1-\ell}(R_{\sqrt h}-R_0)R_0^{\ell-1-j}.
\end{equation}
Multiplying by $a_j$, applying to $D$, and interchanging the finite sums
over $0\le j<\ell\le L-1$ gives
\begin{equation}
 \begin{aligned}
 \sum_{j=0}^{L-1}a_j(R_{\sqrt h}^{\,L-1-j}-R_0^{L-1-j})D=\sum_{\ell=1}^{L-1} R_{\sqrt h}^{\,L-1-\ell}(R_{\sqrt h}-R_0)
       \left(\sum_{j=0}^{\ell-1}a_j e^{-i(\ell-1-j)A}D\right).
 \end{aligned}
\end{equation}
We use the following identity and phase bound
\begin{equation}
 R_{\sqrt h}-R_0=e^{-iA}(e^{-i\sqrt h V}-I),
 \quad
 |e^{-i\sqrt h V(x)}-1|\le\frac{\sqrt h}{r}.
\end{equation}
Each insertion thus contributes a factor of $\sqrt h$. By unitarity, the correction is bounded by $\sqrt h$ times the sum over $\ell=1,\ldots,L-1$ of the weighted norms below. We prove uniformly in $\ell$ that
\begin{equation}\label{eq:onebody-profileweight}
 \norm{\frac1r\sum_{j=0}^{\ell-1}a_j e^{-i(\ell-1-j)A}D}_2
 \le C\max_{0\le j<\ell}|a_j| .
\end{equation}

The integral formula for the numerator of $\widehat D$ gives
\begin{equation}
 \widehat D(\xi)=-4\pi(2\pi)^{-3/2}\int_0^1 s e^{-is|\xi|^2}\dd s.
\end{equation}
After $m$ free steps the phase is $e^{-i(m+s)|\xi|^2}$. Inverting with
the three-dimensional free Schr\"odinger kernel gives, for a fixed constant $c$ determined by the Fourier normalization,
\begin{equation}
 (e^{-imA}D)(x)=c\int_0^1
   \frac{s}{(m+s)^{3/2}}e^{ir^2/(4(m+s))}\dd s,\quad m\ge0 .
\end{equation}
The identity holds in tempered distributions, with integrable amplitude
$s^{-1/2}$ at $m=0$. In the squared weighted norm, $r^{-2}$ cancels the
radial Jacobian. Reindexing by $m=\ell-1-j$ gives
\begin{equation}
 \begin{aligned}
 \norm{\frac1r\sum_{j=0}^{\ell-1}a_j e^{-i(\ell-1-j)A}D}_2^2=4\pi|c|^2\int_0^\infty
   \left|\sum_{m=0}^{\ell-1}a_{\ell-1-m}
     \int_0^1 \frac{s\,e^{ir^2/(4(m+s))}}{(m+s)^{3/2}}\dd s\right|^2\dd r .
 \end{aligned}
\end{equation}
Insert $e^{-\varepsilon r^2}$ with $\varepsilon>0$ before expanding the
square. For the pair $(m,k)$ write $u=m+s$ and $v=k+t$. The product of the two phases gives the regularized Fresnel integral, which for $u\ne v$ satisfies
\begin{equation}\label{eq:onebody-fresnel}
 \abs{\int_0^\infty e^{-\varepsilon r^2}
           e^{ir^2(u^{-1}-v^{-1})/4}\dd r}
 =\frac{\sqrt\pi}{2}\abs{\varepsilon-\tfrac i4(u^{-1}-v^{-1})}^{-1/2}
 \le\sqrt\pi\,\frac{\sqrt{uv}}{|u-v|^{1/2}} .
\end{equation}
The Gaussian cutoff justifies Fubini. Applying the radial estimate and taking absolute values of the coefficient products, we bound the regularized squared norm by
\begin{equation}
 C\max_{0\le j<\ell}|a_j|^2
 \sum_{m,k=0}^{\ell-1}\int_0^1\!\!\int_0^1
 \frac{st}{(m+s)(k+t)|m+s-k-t|^{1/2}}\dd s\dd t .
\end{equation}

For $0<s\le1$, we have
\begin{equation}
 \frac{s}{m+s}\le\frac{1}{m+1}\le\frac{2}{1+m+s}.
\end{equation}
The same bound holds for $t/(k+t)$. Translating each unit square by $(m,k)$ covers $[0,\ell]^2$. Since the integrand is nonnegative, enlarging this square to the whole quadrant gives a bound independent of $\ell$. By symmetry, we integrate over $v>u$ and set $w=v-u$ to obtain
\begin{equation}\label{eq:onebody-kernel}
 \int_0^\infty\int_0^\infty
   \frac{\dd u\dd v}{(1+u)(1+v)|u-v|^{1/2}}
 =2\int_0^\infty\frac{\dd u}{1+u}
   \int_0^\infty\frac{\dd w}{(1+u+w)\sqrt w}
 =4\pi .
\end{equation}
The substitution $w=(1+u)y^2$ gives $\pi/\sqrt{1+u}$ for the inner
integral. Letting $\varepsilon\downarrow0$ in the nonnegative radial
integral before expansion, monotone convergence yields
\cref{eq:onebody-profileweight}. There are $L-1$ insertions, each bounded
by $C\sqrt h\max_j|a_j|$. Since $L-1\le L$, this proves the correction estimate \cref{eq:onebody-correctionclaim}.
\end{proof}

\begin{lemma}\label[lemma]{lem:onebody-profile}
The propagated singular profile $S_{L,h}$ defined in
\cref{eq:sing_profile} satisfies
\begin{equation}
 \|S_{L,h}\|_2\lesssim(\sqrt L+\sqrt h\,L)
 \max_{0\le j<L}|f_j(0)|.
\end{equation}
\end{lemma}

\begin{proof}
Each spatial derivative of $u(x/\sqrt h)$ contributes a factor of $h^{-1/2}$. 
Since $V(x)=-1/|x|$, we have $V(\sqrt h\,x)=h^{-1/2}V(x)$. Thus
\begin{equation}
 C_{\sqrt h}^{-1}AC_{\sqrt h}=h^{-1}A,
 \quad C_{\sqrt h}^{-1}VC_{\sqrt h}=h^{-1/2}V.
\end{equation}
Conjugating the two unitary factors yields
\begin{equation}
 C_{\sqrt h}^{-1}e^{-ihA}C_{\sqrt h}=e^{-iA},\quad
 C_{\sqrt h}^{-1}e^{-ihV}C_{\sqrt h}=e^{-i\sqrt h V}.
\end{equation}
The free step now has time parameter one, and the potential has coefficient $\sqrt h$. Combining the two factors and iterating gives
\begin{equation}
 P_h^k C_{\sqrt h}=C_{\sqrt h}R_{\sqrt h}^{\,k},
 \quad k\ge0.
\end{equation}
By unitarity of the dilation, $\|S_{L,h}\|_2$ equals the norm of the sum on the left below. Adding and subtracting the powers of $R_0$, we obtain
\begin{equation}\label{eq:sums}
 \sum_{j=0}^{L-1}f_j(0)R_{\sqrt h}^{\,L-1-j}D
 =\sum_{j=0}^{L-1}f_j(0)R_0^{L-1-j}D+\sum_{j=0}^{L-1}f_j(0)(R_{\sqrt h}^{\,L-1-j}-R_0^{L-1-j})D .
\end{equation}
Applying \cref{lem:onebody-free-profile,lem:onebody-profile-correction}
and using the triangle inequality and the
unitarity of $C_{\sqrt h}$ proves the result.
\end{proof}

We now restore the local factor $h^{5/4}$. In terms of the physical time $T=Lh$, this gives $\sqrt T\,h^{3/4}$ for the free propagation and $Th^{3/4}$ for the potential correction. Using \cref{eq:onebody-origin} to bound the coefficients, we obtain
\begin{equation}\label{eq:onebody-leadingrate}
 h^{5/4}\|S_{L,h}\|_2
 \le C(\sqrt T+T)h^{3/4}\|\varphi_0\|_{H^2}.
\end{equation}
The constant depends only on the fixed profile and the constants in the Sobolev embedding and the stability estimate in~\cref{eq:onebody-stability}.
Both the periodized weight and the integral
over the full quadrant are bounded independently of the number of steps.
Thus the estimate for the singular contribution is uniform in $h,L,T$ and $\varphi_0$.

\subsection{The higher-order terms}\label{sec:onebody-localbounds} 
Fix $f\in H^2(\RR^3)$ and $0<h\le1$. We estimate the three remainders in \cref{eq:onebody-remparts} in the order in which they appear.

\par\noindent\textbf{The local remainder $R_h(f)$.}
By \cref{eq:onebody-local}, we obtain $R_h(f)$ by subtracting $\Lambda_h(Vf)$ from the one-step error.
Duhamel's formula gives
\begin{equation}
 U_h f=e^{-ihA}f-i\int_0^h e^{-i(h-s)A}VU_s f\dd s.
\end{equation}
Using the definitions of $E_h$ and $\Lambda_h$, we obtain
\begin{equation}\label{eq:onebody-duhamel}
 \begin{aligned}
 E_h f
 &= e^{-ihA}(e^{-ihV}-I)f
    +i\int_0^h e^{-i(h-s)A}VU_s f\dd s,\\
 \Lambda_h(Vf)
 &= -ih\,e^{-ihA}Vf
    +i\int_0^h e^{-i(h-s)A}Vf\dd s.
 \end{aligned}
\end{equation}
Subtracting the second identity from the first and collecting the
terms containing $Vf$ gives
\begin{equation}
 R_h(f)=e^{-ihA}(e^{-ihV}-I+ihV)f
    +i\int_0^h e^{-i(h-s)A}V(U_s-I)f\dd s.
\end{equation}
Both estimates follow from~\cite[Lemma~35]{FangWu2026} with $B=V$ and $v=f$. For completeness, we give the proofs in our notation.

By unitarity of $e^{-ihA}$, the first term has norm
$\|(e^{-ihV}-I+ihV)f\|_2$. Applying the pointwise inequality
\begin{equation}
 |e^{-iz}-1+iz|\le C\min(|z|,|z|^2)
\end{equation}
with $z=hV(x)$ gives
\begin{equation}
 |e^{-ihV(x)}-1+ihV(x)|\le C\min(h/r,h^2/r^2).
\end{equation}
Splitting the radial integral at $r=h$ and using the embedding $H^2(\RR^3)\hookrightarrow L^\infty(\RR^3)$, we obtain
\begin{equation}\label{eq:onebody-phase-l2}
 \|(e^{-ihV}-I+ihV)f\|_2^2
 \lesssim \|f\|_\infty^2
 \left(h^2\int_0^h\dd r+h^4\int_h^\infty r^{-2}\dd r\right)
 \lesssim h^3\|f\|_{H^2}^2.
\end{equation}
Taking the square root bounds the first term by $Ch^{3/2}\|f\|_{H^2}$.

For the integral term, we estimate $V(U_s-I)f$.
The spectral theorem and the $H^2$ stability estimate in~\cref{eq:onebody-stability} give, respectively,
\begin{equation}
 \|(U_s-I)f\|_2\le s\|Hf\|_2\lesssim s\|f\|_{H^2},
 \quad
 \|(U_s-I)f\|_{H^2}\lesssim\|f\|_{H^2}.
\end{equation}
By Hardy's inequality and interpolation between these two estimates,
\begin{equation}
 \|V(U_s-I)f\|_2\le 2\|\nabla(U_s-I)f\|_2
 \lesssim s^{1/2}\|f\|_{H^2}.
\end{equation}
Finally, $e^{-i(h-s)A}$ is unitary, and integrating $s^{1/2}$ from zero to $h$ gives $\tfrac23 h^{3/2}$. Thus
\begin{equation}
 \|R_h(f)\|_2
 \le \|(e^{-ihV}-I+ihV)f\|_2
    +\int_0^h\|V(U_s-I)f\|_2\dd s
 \lesssim h^{3/2}\|f\|_{H^2}.
\end{equation}

\par\noindent\textbf{The regular term $\Lambda_h g_f$.}
Let $w=f-f(0)\chi$, so that $g_f=-w/r$.
Since $\chi(0)=1$ and point evaluation is continuous on
$H^2(\mathbb R^3)$, we have, for the fixed cutoff $\chi$,
\begin{equation}
 w(0)=0,\quad \|w\|_{H^2}\lesssim\|f\|_{H^2}.
\end{equation}

First suppose that $w$ is smooth and compactly supported.
For each $\omega\in S^2$, the function $r\mapsto w(r\omega)$
vanishes at $r=0$. Applying the one-dimensional Hardy inequality
on each ray and integrating over $\omega$ gives
\begin{equation}
 \left\|\frac{w}{r^2}\right\|_2^2
=\int_{S^2}\int_0^\infty\frac{|w(r\omega)|^2}{r^2}\dd r\dd\omega
 \le 4\int_{S^2}\int_0^\infty|\partial_r w(r\omega)|^2\dd r\dd\omega.
\end{equation}
Bounding the radial derivative by the length of the gradient gives the first inequality below. 
The second follows from the three-dimensional Hardy inequality in \cref{eq:onebody-hardy} applied to each first derivative of $w$.
\begin{equation}
 \|w/r^2\|_2\le 2\|\nabla w/r\|_2,\quad
 \|\nabla w/r\|_2\le 2\|\nabla^2 w\|_2.
\end{equation}
Both bounds extend to all $w\in H^2(\mathbb R^3)$ with $w(0)=0$
by smooth approximation in $H^2$. To preserve the vanishing
condition, we subtract from each approximant its value at the
origin times $\chi$.
Hardy's inequality and the quotient rule also give
\begin{equation}
 \left\|\frac{w}{r}\right\|_2\le 2\|\nabla w\|_2,
 \quad
 \nabla\left(\frac{w}{r}\right)
 =\frac{\nabla w}{r}-\frac{xw}{r^3}.
\end{equation}
Combining these bounds yields
\begin{equation}
\|g_f\|_{H^1}\lesssim\|w\|_{H^2}\lesssim\|f\|_{H^2}.
\end{equation}

The elementary multiplier bound and Plancherel's identity give
\begin{equation}
 |e^{-is|\xi|^2}-1|\lesssim\sqrt{s}\,|\xi|,
 \quad \|(e^{-isA}-I)g_f\|_2\lesssim\sqrt{s}\,\|\nabla g_f\|_2.
\end{equation}
Factoring the unitary $e^{-i(h-s)A}$ out of the difference in the definition of $\Lambda_h$ leaves $e^{-isA}-I$. Hence
\begin{equation}
 \|\Lambda_h g_f\|_2
 \le \int_0^h\|(e^{-isA}-I)g_f\|_2\dd s
 \lesssim \|\nabla g_f\|_2\int_0^h\sqrt{s}\dd s
 \lesssim h^{3/2}\|f\|_{H^2}.
\end{equation}

\par\noindent\textbf{The cutoff error $-f(0)\Lambda_h((\chi-1)/r)$.}
The function $(\chi-1)/r$ vanishes near the origin and agrees with the harmonic function $-1/r$ outside a compact set. Its Laplacian is therefore smooth and compactly supported. Integrating
the free evolution equation from $h-s$ to $h$ in the sense of tempered distributions and substituting into the definition of $\Lambda_h$, we obtain
\begin{equation}
 \Lambda_h\left(\frac{\chi-1}{r}\right)
 =-\int_0^h\int_{h-s}^h e^{-itA}A\left(\frac{\chi-1}{r}\right)\dd t\dd s.
\end{equation}
The inner integration interval has length $s$. By unitarity of
$e^{-itA}$ on $L^2$ and $\int_0^h s\dd s=h^2/2$, we obtain
\begin{equation}
 \left\|\Lambda_h\left(\frac{\chi-1}{r}\right)\right\|_2
 \le \frac{h^2}{2}\left\|A\left(\frac{\chi-1}{r}\right)\right\|_2
 \lesssim h^2.
\end{equation}
Writing $\chi/r=1/r+(\chi-1)/r$ and applying the profile identity
$\Lambda_h(1/r)=h^{5/4}C_{\sqrt h}D$, we conclude that
\begin{equation}\label{eq:onebody-cut}
 \Lambda_h(\chi/r)=h^{5/4}C_{\sqrt h}D+O_{L^2}(h^2).
\end{equation}
In \cref{eq:onebody-remparts}, the cutoff error carries the coefficient $-f(0)$. Since $|f(0)|\lesssim\|f\|_{H^2}$, we have
\begin{equation}
 \big\|-f(0)\Lambda_h((\chi-1)/r)\big\|_2\le Ch^2\|f\|_{H^2},
\end{equation}
where $C$ depends only on the fixed cutoff $\chi$ and the Sobolev embedding constant.

Combining these three one-step estimates with
\cref{eq:onebody-remparts} gives
\begin{equation}\label{eq:onebody-local-profile-error}
 \big\|E_h f+f(0)h^{5/4}C_{\sqrt h}D\big\|_2
 \lesssim h^{3/2}\|f\|_{H^2}.
\end{equation}

By the reverse triangle inequality and unitarity of the dilation, \cref{eq:onebody-local-profile-error} gives
\begin{equation}\label{eq:onebody-local-asymptotics}
 \|E_h f\|_2
 =h^{5/4}|f(0)|\,\|D\|_2
 +O(h^{3/2}\|f\|_{H^2}).
\end{equation}
By unitarity of $P_h$ and \cref{eq:onebody-cut,eq:onebody-origin}, the cutoff error contributes at most $CTh\|\varphi_0\|_{H^2}$
over all steps. For the full remainder, the triangle inequality applied to \cref{eq:onebody-local-profile-error} gives only
$CTh^{1/2}\|\varphi_0\|_{H^2}$. 

To improve this rate, we regroup
the remainder as in \cref{eq:onebody-three} and use the following estimate to retain the propagation between steps for each term.
\begin{lemma}[Free propagation and potential correction]
\label[lemma]{lem:onebody-propagation}
Fix $0<h\le1$ and a positive integer $L$.
For $z_0,\ldots,z_{L-1}\in L^2(\RR^3)$, let $v_\ell$
be the free partial sums defined in \cref{eq:ideas-partial-sums}.
If $v_\ell/r\in L^2(\RR^3)$ for $1\le\ell<L$, then
\begin{equation}\label{eq:onebody-propagate}
 \left\|
 \sum_{j=0}^{L-1}P_h^{L-1-j}z_j
 \right\|_2
 \le
 \|v_L\|_2
 +h\sum_{\ell=1}^{L-1}\|v_\ell/r\|_2.
\end{equation}
\end{lemma}

\begin{proof}
Applying the telescoping identity to
$P_h^{L-1-j}-e^{-i(L-1-j)hA}$ and interchanging
the finite sums over $j$ and $\ell$ gives
\begin{equation}\label{eq:onebody-propagation-identity}
 \sum_{j=0}^{L-1}P_h^{L-1-j}z_j
 =v_L+\sum_{\ell=1}^{L-1}
 P_h^{L-1-\ell}(P_h-e^{-ihA})v_\ell.
\end{equation}
To estimate the correction, we use
\begin{equation}
 P_h-e^{-ihA}=e^{-ihA}(e^{-ihV}-I),
 \quad |e^{-ihV(x)}-1|\le h/r.
\end{equation}
Unitarity and the triangle inequality now give
\cref{eq:onebody-propagate}.
\end{proof}
We use this estimate to control the combined remainder after removing the leading singular profile.

\begin{lemma}[Accumulated remainder]\label[lemma]{lem:onebody-remainder}
Let $P_h$ and $U_h$ be as in \cref{thm:coulomb-onebody}, and write $E_h=P_h-U_h$.
Fix $0<h\le 1$ and a positive integer $L$, and set $T=Lh$.
For $\varphi_0\in H^2(\mathbb{R}^3)$, let $f_j=U_h^j\varphi_0$
for $0\le j<L$. 
With the unitary dilation $C_{\sqrt h}$ from \cref{eq:onebody-dilation} and the profile $D$ defined by its Fourier transform in \cref{eq:onebody-profile}, the accumulated remainder satisfies
\begin{equation}
 \left\|\sum_{j=0}^{L-1} P_h^{L-1-j}
 \bigl(E_h f_j+f_j(0)h^{5/4}C_{\sqrt h}D\bigr)\right\|_2
 \le C(\sqrt T+T)h^{5/6}\|\varphi_0\|_{H^2},
\end{equation}
where $C$ is independent of $h$, $L$, $T$, and $\varphi_0$.
\end{lemma}
\begin{proof}
By homogeneity, we may assume that $\|\varphi_0\|_{H^2}=1$.
We first identify the remainder after removing the leading singular
term from the one-step error. 
For $f\in H^2(\RR^3)$, we claim that
\begin{equation}
 \frac{\dd}{\dd s}\big(e^{-i(h-s)A}VU_s f\big)
 =-i e^{-i(h-s)A}(VH-AV)U_s f
 \notag
\end{equation}
in the sense of distributions. Indeed, for any Schwartz function $g$,
\begin{equation}
 \langle g,e^{-i(h-s)A}VU_s f\rangle
 =\langle V e^{i(h-s)A}g,U_s f\rangle .\notag
\end{equation}
Both factors on the right are continuously differentiable in $L^2$.
For the first, the free evolution preserves the Schwartz class
and Hardy's inequality gives $V:H^1\to L^2$.
For the second, $f\in D(H)$.
Differentiating this scalar product proves the claim.

We now integrate by parts with the weight $h-s$ in the first
identity of \cref{eq:onebody-duhamel}. The boundary term at $s=0$
contributes $ih e^{-ihA}Vf$. Thus
\begin{equation}\label{eq:onebody-source}
 E_h f=e^{-ihA}(e^{-ihV}-I+ihV)f
 +\int_0^h(h-s)e^{-i(h-s)A}(VH-AV)U_s f\dd s.
\end{equation}
For $v\in C_c^\infty(\RR^3)$, the identities $\Delta V=4\pi\delta_0$
and $\nabla V=x/r^3$ give, by the product rule in the sense of
distributions,
\begin{equation}\label{eq:onebody-source-split}
 (VH-AV)v=[\Delta,V]v+V^2v=4\pi v(0)\delta_0+G(v),
 \quad G(v)=2\frac{x}{r^3}\cdot\nabla v+\frac{v}{r^2}.
\end{equation}

Sobolev embedding controls the coefficient of the point source.
Hardy's inequality applied to $v$ and its first derivatives
controls the regular part. More precisely,
\begin{equation}
 |v(0)|\lesssim\|v\|_{H^2},
 \quad \|rG(v)\|_2\lesssim\|v\|_{H^2}.
\end{equation}
The identity therefore extends by density to $v\in H^2(\RR^3)$.
Applying it with $v=U_s f$ in \cref{eq:onebody-source}, we separate
the initial value from the increment in the coefficient of
$4\pi\delta_0$ by writing
\begin{equation}
 (U_s f)(0)=f(0)+\big((U_s f)(0)-f(0)\big).
\end{equation}
The contribution of $f(0)$ is exactly the leading singular term.
To see the sign, set $t=h-s$ and use \cref{eq:onebody-profile}.
The Fourier transform of the integrated point source is
\begin{equation}
 \mathcal F\left(4\pi\int_0^h(h-s)e^{-i(h-s)A}\delta_0\dd s\right)(\xi)
 =\frac{4\pi}{(2\pi)^{3/2}}\int_0^h t e^{-it|\xi|^2}\dd t
 =-h^2\widehat D(\sqrt h\,\xi).
\end{equation}
Fourier inversion therefore gives
\begin{equation}\label{eq:onebody-profile-source}
 h^{5/4}C_{\sqrt h}D
 =-4\pi\int_0^h t e^{-itA}\delta_0\dd t.
\end{equation}
Moving this contribution, with its coefficient $f(0)$, to the
left gives
\begin{equation}\label{eq:onebody-three}
\begin{aligned}
 E_h f&+f(0)h^{5/4}C_{\sqrt h}D
 = e^{-ihA}(e^{-ihV}-I+ihV)f \\
 &+\int_0^h(h-s)e^{-i(h-s)A}G(U_s f)\dd s +4\pi\int_0^h(h-s)\big((U_s f)(0)-f(0)\big)
           e^{-i(h-s)A}\delta_0\dd s.
\end{aligned}
\end{equation}

By \cref{eq:onebody-remparts}, the left-hand side of
\cref{eq:onebody-three} is precisely the combined remainder
\begin{equation}
 R_h(f)+\Lambda_h g_f-f(0)\Lambda_h((\chi-1)/r).
\end{equation}
The right-hand side gives a decomposition of this remainder into three contributions. We initially interpret the two time integrals by testing against Schwartz functions. The estimates below show that both integrals are represented by functions in $L^2(\RR^3)$.

We apply \cref{lem:onebody-propagation} separately to each of the three contributions. For each term, let $z_j$ denote its value at $f=f_j$ and let $v_\ell$ be the corresponding free partial sum defined in \cref{eq:ideas-partial-sums}.
In view of \cref{eq:onebody-propagate}, it suffices in each case to estimate
\begin{equation}
 \|v_L\|_2
 \quad\text{and}\quad
 \|v_\ell/r\|_2,\quad 1\le\ell<L.
\end{equation}
\par\noindent\textbf{First term in \cref{eq:onebody-three}:
potential phase remainder.}
Here
\begin{equation}
 z_j=e^{-ihA}(e^{-ihV}-I+ihV)f_j.
\end{equation}
Substituting this expression into the definition of $v_\ell$ in
\cref{lem:onebody-propagation} gives
\begin{equation}
 v_\ell=\sum_{j=0}^{\ell-1}e^{-i(\ell-j)hA}(e^{-ihV}-I+ihV)f_j.
\end{equation}
The one-step phase estimate and \cref{eq:onebody-stability} give
\begin{equation}
 \|(e^{-ihV}-I+ihV)f_j\|_2\lesssim h^{3/2}.
\end{equation}
We also use
\begin{equation}\label{eq:onebody-phase-spatial}
 \|(e^{-ihV}-I+ihV)f_j\|_1+\|r(e^{-ihV}-I+ihV)f_j\|_2\lesssim h^2.
\end{equation}
Indeed, the quadratic phase bound gives
\begin{equation}
 |e^{-ihV(x)}-1+ihV(x)|\lesssim h^2/r^2.
\end{equation}
For the $L^1$ estimate, we integrate $|f_j|/r^2$ on the unit ball using the bound $\|f_j\|_\infty$. Outside the ball we use Cauchy-Schwarz, since $r^{-2}$ is square integrable there. For the weighted $L^2$ bound we use Hardy's inequality
\begin{equation}
 \|f_j/r\|_2\le2\|\nabla f_j\|_2.
\end{equation}
Both estimates are uniform in $j$ by \cref{eq:onebody-stability}.

In the expansion of $\|v_L\|_2^2$, the diagonal terms contribute
at most $CLh^3$. For a pair $j<k$ separated by $m=k-j$ steps,
Cauchy-Schwarz and unitarity bound the absolute value of the inner
product by $Ch^3$. Moving one propagator across the inner product
leaves a single free evolution for time $mh$. We can therefore
also use the free Schr\"odinger dispersive estimate
\begin{equation}
 \|e^{-itA}g\|_\infty\lesssim |t|^{-3/2}\|g\|_1,\quad t\ne0.
\end{equation}
This estimate follows from the explicit kernel of the
free Schr\"odinger evolution. Applying it at time $mh$
and pairing in $L^\infty$ and $L^1$, we use
\cref{eq:onebody-phase-spatial} to bound each $L^1$ norm by $Ch^2$.

The two bounds have the same order at $m=h^{-1/3}$.
We use the unitary bound up to this separation and the
dispersive bound beyond it. Counting the $L-m$ pairs
at each separation $1\le m<L$ gives
\begin{equation}\label{eq:onebody-first-quadratic}
 \|v_L\|_2^2\lesssim L\left(h^3(1+h^{-1/3})
+h^{5/2}\sum_{m>h^{-1/3}}m^{-3/2}\right)\lesssim Lh^{8/3}.
\end{equation}
The tail sum is $O(h^{1/6})$ by integral comparison. Taking the square
root and using $Lh=T$ gives $\|v_L\|_2\lesssim\sqrt T\,h^{5/6}$.

For the weighted partial sums we use the estimate
\begin{equation}\label{eq:onebody-fixedtime}
 \|r^{-1}e^{-itA}g\|_2\le |t|^{-1}\|rg\|_2,\quad t\ne0.
\end{equation}
For smooth, compactly supported $g$, we expand $|x-y|^2$ in
the free Schr\"odinger kernel and set $x=2t\xi$.
With the unitary Fourier convention, this gives
\begin{equation}
 \|r^{-1}e^{-itA}g\|_2
 =(2|t|)^{-1}\big\||\xi|^{-1}\widehat{e^{i|\cdot|^2/(4t)}g}\big\|_2.
\end{equation}
Hardy's inequality in $\xi$ and Plancherel bound the Fourier norm by $2\|rg\|_2$. By density, $r^{-1}e^{-itA}r^{-1}$ extends to a bounded operator on $L^2$ with norm at most $|t|^{-1}$.
We apply \cref{eq:onebody-fixedtime} to the phase remainder before free propagation, with elapsed time $(\ell-j)h$. The weighted bound in \cref{eq:onebody-phase-spatial} then gives
\begin{equation}\label{eq:onebody-first-harmonic}
 \|v_\ell/r\|_2\lesssim h\sum_{m=1}^{\ell}m^{-1}
 \lesssim h(1+\log\ell).
\end{equation}
In \cref{eq:onebody-propagate}, the free sum and the weighted correction are bounded by constant multiples of the first and second terms below, respectively. After $L$ steps we obtain
\begin{equation}\label{eq:onebody-phase-total}
 \left\|\sum_{j=0}^{L-1}P_h^{L-1-j}z_j\right\|_2
 \lesssim \sqrt Th^{5/6}+Th(1+\log L).
\end{equation} 

\par\noindent\textbf{Second term in \cref{eq:onebody-three}: regular source term.}
Here
\begin{equation}
 z_j=\int_0^h(h-s)e^{-i(h-s)A}G(U_sf_j)\dd s.
\end{equation}
On the $j$-th time interval the local time is $s-jh$. Since
$U_{s-jh}f_j=U_s\varphi_0$, the free partial sum is
\begin{equation}
 v_\ell=\sum_{j=0}^{\ell-1}\int_{jh}^{(j+1)h}
 \big((j+1)h-s\big)e^{-i(\ell h-s)A}G(U_s\varphi_0)\dd s.
\end{equation}
To bound $\|v_L\|_2$, we use the weighted Kato smoothing estimate for the free Schr\"odinger evolution~\cite{KatoYajima1989,BezSugimoto2017}.
With $A=-\Delta$, it reads
\begin{equation}\label{eq:onebody-smooth}
 \int_{\mathbb R}\|r^{-1}e^{-itA}f\|_2^2\dd t
 =\int_{\mathbb R}\!\int_{\mathbb R^3}
 \frac{|(e^{it\Delta}f)(x)|^2}{|x|^2}\dd x\dd t
 \lesssim\|f\|_2^2.
\end{equation}
First take $\widehat f$ smooth and compactly supported away from
the origin. Plancherel's identity in time pairs spatial frequencies
with the same value of $|\xi|^2$. Writing the frequencies as
$\rho\omega$ and $\sigma\omega'$, we obtain the radial constraint
\begin{equation}
 \delta(\rho^2-\sigma^2)=\frac{1}{2\rho}\,\delta(\sigma-\rho),
 \quad \rho,\sigma>0.
\end{equation}
Integrating in $\sigma$ thus gives the factor $1/(2\rho)$.
Since the Fourier transform of $r^{-2}$ is a constant multiple of
$|\xi|^{-1}$, the left-hand side of \cref{eq:onebody-smooth} is
a constant multiple of
\begin{equation}
 \int_0^\infty \rho^2\dd\rho\int_{S^2}\!\int_{S^2}
 \frac{\widehat f(\rho\omega)\overline{\widehat f(\rho\omega')}}
      {|\omega-\omega'|}\dd\omega\dd\omega'.
\end{equation}
The integral of the angular kernel in either variable is $4\pi$.
Schur's test on $S^2$ and spatial Plancherel give the bound, which
extends to $f\in L^2$ by density.
By duality, 
\begin{equation} \label{eq:onebody-dual-smooth}
\left\|\int e^{isA}r^{-1}g(s)\dd s\right\|_2
\lesssim\|g\|_{L^2_{s,x}}.
\end{equation}
Factor $e^{-iTA}$ out of $v_L$ and apply
this estimate on the whole interval $[0,T]$. Using
$\|rG(U_s\varphi_0)\|_2\lesssim1$ gives
\begin{equation}
 \|v_L\|_2^2\lesssim\sum_{j=0}^{L-1}\int_{jh}^{(j+1)h}
 \big((j+1)h-s\big)^2\|rG(U_s\varphi_0)\|_2^2\dd s\lesssim Th^2.
\end{equation}
For the weighted norm, apply the bounded extension of
$r^{-1}e^{-itA}r^{-1}$ from \cref{eq:onebody-fixedtime} to
$rG(U_s\varphi_0)$ at $t=\ell h-s>0$. Since
$\|rG(U_s\varphi_0)\|_2\lesssim1$, we obtain
\begin{equation}\label{eq:onebody-second-harmonic}
\|v_\ell/r\|_2\lesssim\sum_{j=0}^{\ell-1}\int_{jh}^{(j+1)h}
 \frac{(j+1)h-s}{\ell h-s}\dd s\lesssim h(1+\log\ell).
\end{equation}
The quotient is one on the last interval and at most
$1/(\ell-1-j)$ on each earlier interval. Thus the two bounds in \cref{eq:onebody-propagate} are
\begin{equation}\label{eq:onebody-regular-total}
 \|v_L\|_2\lesssim h\sqrt T,
 \quad h\sum_{\ell=1}^{L-1}\|v_\ell/r\|_2\lesssim Th(1+\log L).
\end{equation}
The regular source therefore contributes at most
$C(h\sqrt T+Th(1+\log L))$ after $L$ steps.

\par\noindent\textbf{Third term in \cref{eq:onebody-three}: point-source term.}
Here
\begin{equation}
 z_j=4\pi\int_0^h(h-s)
 \bigl((U_sf_j)(0)-f_j(0)\bigr)
 e^{-i(h-s)A}\delta_0\dd s.
\end{equation}
We first estimate the change in the value of the exact state at the origin. We have
\begin{equation}
 \|(U_t-U_s)\varphi_0\|_2\le |t-s|\|H\varphi_0\|_2,
 \quad \|(U_t-U_s)\varphi_0\|_{H^2}\lesssim 1.
\end{equation}
Applying the interpolation inequality
\begin{equation}
 \|f\|_\infty\lesssim\|f\|_2^{1/4}\|\Delta f\|_2^{3/4}
\end{equation}
to the difference gives, uniformly in $s,t$,
\begin{equation}\label{eq:onebody-pointwise-increment}
 |(U_t\varphi_0)(0)-(U_s\varphi_0)(0)|\lesssim |t-s|^{1/4}.
\end{equation}
To estimate the accumulated point source, we also need
the following integrated bound on the time increments
at the origin.
\begin{equation}\label{eq:onebody-time}
 \int_0^T\!\int_0^T
 \frac{|(U_t\varphi_0)(0)-(U_s\varphi_0)(0)|^2}{|t-s|^{3/2}}
 \dd s\dd t\lesssim T.
\end{equation}
For a smooth function $g(t,x)$ of rapid decay, Cauchy-Schwarz in the
spatial frequency gives, for $\tau\ne0$,
\begin{equation}
 |\widehat{g(\cdot,0)}(\tau)|^2\lesssim|\tau|^{-1/2}
 \int_{\mathbb R^3}(\tau^2+|\xi|^4)|\widehat g(\tau,\xi)|^2\dd\xi .
\end{equation}
Here the factor $|\tau|^{-1/2}$ comes from
$\int_{\mathbb R^3}(\tau^2+|\xi|^4)^{-1}\dd\xi=C|\tau|^{-1/2}$.
Integrating against $|\tau|^{1/2}\dd\tau$ and applying Plancherel
gives the bound
\begin{equation}\label{eq:onebody-origin-trace}
 \|g(\cdot,0)\|_{\dot H^{1/4}(\mathbb R)}^2
 \lesssim \|\partial_tg\|_{L^2_{t,x}}^2+\|\Delta_xg\|_{L^2_{t,x}}^2.
\end{equation}
Here $\dot H^{1/4}(\RR)$ denotes the homogeneous
Sobolev space in time. For the trace $t\mapsto g(t,0)$
at the spatial origin, the squared seminorm is
\begin{equation}
 \|g(\cdot,0)\|_{\dot H^{1/4}(\mathbb R)}^2
 =\int_{\mathbb R}|\tau|^{1/2}|\widehat{g(\cdot,0)}(\tau)|^2\dd\tau.
\end{equation}
Its difference-quotient representation follows from Plancherel
and the identity
\begin{equation}
 \int_{\mathbb R}|e^{i\tau s}-1|^2|s|^{-3/2}\dd s=C|\tau|^{1/2}.
\end{equation}
The exponent $1/4$ is natural here, since the radial
change of variables $q=|\xi|^2$ in three dimensions
produces the same frequency weight $q^{1/2}$ in the
point-source estimate \cref{eq:onebody-pointsource-l2}
below.

Choose a fixed $\eta\in C_c^\infty((-1,2))$ equal to one on $[0,1]$.
By density, we may apply \cref{eq:onebody-origin-trace} to
\begin{equation}
 g(t,x)=\eta(t/T)\bigl((U_t\varphi_0)(x)-\varphi_0(x)\bigr).
\end{equation}
On the support of the cutoff,
\begin{equation}
 T^{-1}\|(U_t-I)\varphi_0\|_2\le 2\|H\varphi_0\|_2.
\end{equation}
Differentiating in time and using \cref{eq:onebody-stability} for the
spatial derivatives therefore gives
\begin{equation}
 \|\partial_t g\|_{L^2_{t,x}}+\|\Delta_x g\|_{L^2_{t,x}}
 \lesssim\sqrt T.
\end{equation}
On $[0,T]$ we have $g(t,0)=(U_t\varphi_0)(0)-\varphi_0(0)$.
Restricting the difference-quotient integral to $[0,T]^2$ proves
\cref{eq:onebody-time}.

We now combine the point sources from the individual steps.
On each interval $I_j=[jh,(j+1)h)$, define
\begin{equation}
 d(s)=\bigl((j+1)h-s\bigr)\bigl((U_s\varphi_0)(0)-f_j(0)\bigr),
 \quad s\in I_j,\quad 0\le j<L,
\end{equation}
and extend $d$ by zero elsewhere. We claim that
\begin{equation}\label{eq:onebody-cell}
 \|d\|_{\dot H^{1/4}(\mathbb R)}^2\lesssim Th^2.
\end{equation}
First consider $s,t$ in the same interval $I_j$.
Taking differences of the two factors in turn and applying \cref{eq:onebody-pointwise-increment} at times $t$ and $jh$, we obtain
\begin{equation}
 |d(s)-d(t)|\le h\,|(U_s\varphi_0)(0)-(U_t\varphi_0)(0)|+Ch^{1/4}|s-t|.
\end{equation}
After squaring and integrating against $|s-t|^{-3/2}$, the first term contributes at most $CTh^2$ over all such pairs by \cref{eq:onebody-time}. For the second term, the contribution
on each interval is bounded by a constant times
\begin{equation}
 h^{1/2}\int_0^h\int_0^h |s-t|^{1/2}\dd s\dd t
 \lesssim h^3.
\end{equation}
For times in different intervals, we bound the squared difference
by twice the sum of the squares. This also covers the case in
which one time lies outside $[0,T]$. For $s$ in the interior of
$I_j$, direct integration gives
\begin{equation}
 \int_{\RR\setminus I_j}\frac{\dd t}{|s-t|^{3/2}}
 =\frac{2}{\sqrt{s-jh}}+\frac{2}{\sqrt{(j+1)h-s}}.
\end{equation}
The integral of the right-hand side over $I_j$ is $O(\sqrt h)$.
Since $|d(s)|^2\lesssim h^{5/2}$, the contribution is again
$O(h^3)$ per interval. Summing over the $L$ intervals gives
$O(Th^2)$, proving \cref{eq:onebody-cell}.

For the third term, we have
\begin{equation}
 v_L=4\pi\int_0^T d(s)e^{-i(T-s)A}\delta_0\dd s.
\end{equation}
Its spatial Fourier transform is a constant multiple of
$e^{-iT|\xi|^2}\widehat d(-|\xi|^2)$, where $\widehat d$ denotes
the Fourier transform in time. Spatial Plancherel and the change
of radial variable $q=|\xi|^2$ give
\begin{equation}\label{eq:onebody-pointsource-l2}
 \|v_L\|_2^2\lesssim\int_0^\infty|\widehat d(-q)|^2 q^{1/2}\dd q
 \le\|d\|_{\dot H^{1/4}(\mathbb R)}^2\lesssim Th^2.
\end{equation}

It remains to estimate $\|v_\ell/r\|_2$. In the integral for $v_\ell$, set $\tau=\ell h-s$. On each of the first $\ell$ intervals, the time remaining in
the step is bounded by both $h$ and $\tau$. 
Together with \cref{eq:onebody-pointwise-increment},
this gives
\begin{equation}
 |d(\ell h-\tau)|\lesssim h^{1/4}\min(h,\tau).
\end{equation}
The free kernel is a constant multiple of $\tau^{-3/2}e^{ir^2/(4\tau)}$,
so the integral in $\tau$ converges at zero. Before expanding the square in the radial integral for $\|v_\ell/r\|_2^2$, we insert the
factor $e^{-\varepsilon r^2}$ with $\varepsilon>0$. Fubini's theorem
and \cref{eq:onebody-fresnel} then bound the absolute value of the
radial integral for the pair $(\tau,\sigma)$ by
\begin{equation}
 C\frac{\sqrt{\tau\sigma}}{|\tau-\sigma|^{1/2}}.
\end{equation}
After multiplying by the two kernel amplitudes, we use
\begin{equation}
 \frac{\min(h,\tau)}{\tau}\le\frac{2h}{h+\tau},
 \quad \frac{\min(h,\sigma)}{\sigma}\le\frac{2h}{h+\sigma}.
\end{equation}
The resulting bound is independent of $\varepsilon$. As $\varepsilon\downarrow0$,
the regularized integrand in the original squared norm increases
to $|v_\ell(x)|^2/r^2$. Monotone convergence therefore gives
\begin{equation}
 \|v_\ell/r\|_2^2\lesssim h^{5/2}\int_0^\infty\!\int_0^\infty
 \frac{\dd\tau\dd\sigma}{(h+\tau)(h+\sigma)|\tau-\sigma|^{1/2}}
 \lesssim h^2 .
\end{equation}
The double integral equals $4\pi h^{-1/2}$ by scaling
\cref{eq:onebody-kernel}. We have thus shown that
\begin{equation}\label{eq:onebody-point-total}
 \|v_L\|_2\lesssim h\sqrt T,
 \quad h\sum_{\ell=1}^{L-1}\|v_\ell/r\|_2\lesssim Th.
\end{equation}
By \cref{eq:onebody-propagate}, the point source contributes at most $C(h\sqrt T+Th)$ after $L$ steps.

\par\noindent\textbf{Summation in time.}
Combining the bounds in
\cref{eq:onebody-phase-total,eq:onebody-regular-total,eq:onebody-point-total} by the triangle inequality and using $h\le h^{5/6}$ for $0<h\le1$, we obtain
\begin{equation}
 \left\|\sum_{j=0}^{L-1}P_h^{L-1-j}
 \big(E_hf_j+f_j(0)h^{5/4}C_{\sqrt h}D\big)\right\|_2
 \lesssim\sqrt T\,h^{5/6}+Th(1+\log L).
\end{equation}
For $T\le1$, there are at most $1/h$ steps. Hence
\begin{equation}
 h(1+\log L)
 \le h^{5/6}\,h^{1/6}\bigl(1+\log(1/h)\bigr)
 \lesssim h^{5/6}.
\end{equation}
This gives the short-time bound $C(\sqrt T+T)h^{5/6}$.

For $T>1$, we take blocks of $\lfloor1/h\rfloor$ steps, with a possibly shorter final block. Each full block has duration between $1/2$ and $1$, so at most $2T+1$ blocks suffice. By \cref{eq:onebody-stability}, the short-time estimate gives a uniform bound of $Ch^{5/6}$ per block.
Summing these bounds by unitarity of $P_h$ and restoring the initial norm by homogeneity gives
$CTh^{5/6}\|\varphi_0\|_{H^2}$.
\end{proof}
\begin{proof}[Proof of \cref{thm:coulomb-onebody}]
At time $T=Lh$, we compare the $L$ splitting steps with the exact evolution over the same interval. Telescoping and using \cref{eq:onebody-remparts} give
\begin{equation}
\begin{aligned}
 (P_h^L-U_h^L)\varphi_0
 =\sum_{j=0}^{L-1}P_h^{L-1-j}E_h f_j =-h^{5/4}S_{L,h}
   +\sum_{j=0}^{L-1}P_h^{L-1-j}
    \bigl(E_h f_j+f_j(0)h^{5/4}C_{\sqrt h}D\bigr).
\end{aligned}
\end{equation}
The singular contribution is bounded by
\cref{eq:onebody-leadingrate}, while
\cref{lem:onebody-remainder} bounds the combined accumulated
remainder. The triangle inequality therefore gives
\begin{equation}
 \|(P_h^L-U_h^L)\varphi_0\|_2
 \le C(\sqrt T+T)
       \bigl(h^{3/4}+h^{5/6}\bigr)
       \|\varphi_0\|_{H^2}.
\end{equation}
Since $h^{5/6}\le h^{3/4}$ for $0<h\le1$, enlarging the
constant proves the theorem.
\end{proof}

\begin{rem}[Order of the Lie-Trotter factors]
\label{rem:onebody-order}
Applying the kinetic evolution first changes the local
error representation, but the bound in
\cref{thm:coulomb-onebody} still holds.
Since $A$ and $V$ have real coefficients, complex
conjugation maps the reversed product to $P_h^*$
and $U_T$ to $U_T^*$. By unitarity,
\begin{equation}\label{eq:onebody-order-transfer}
 \left\|\bigl((e^{-ihV}e^{-ihA})^L-U_T\bigr)\varphi_0\right\|_2
 =\left\|(P_h^L-U_T)\overline{U_T\varphi_0}\right\|_2,
 \quad T=Lh.
\end{equation}
We apply \cref{thm:coulomb-onebody} to the conjugated
final state. Since conjugation preserves the $H^2$ norm,
\cref{eq:onebody-stability} yields
\begin{equation}
 \left\|\bigl((e^{-ihV}e^{-ihA})^L-U_T\bigr)\varphi_0\right\|_2
 \le C(\sqrt T+T)h^{3/4}\|\varphi_0\|_{H^2},
\end{equation}
where $C$ is independent of $h$, $L$, $T$, and $\varphi_0$.
\end{rem}

\section{Many-body upper bound for Coulomb Trotter splitting} \label{sec:manybody-coulomb}
\subsection{Setting and proof strategy}
\label{subsec:manybody-ideas}

We prove \cref{thm:coulomb-manybody} for the
many-body Hamiltonian in \cref{eq:manybody-setup},
using the notation of \cref{subsec:problem-setup}.
Throughout this section, constants may depend on
$c_0$ but are independent of $N$, $h$, $L$, $T$,
and the initial state.

We separate the relative coordinates of each pair from the remaining variables, as in~\cite{FangWuSoffer2025,FangWu2026}. For $p=\{a,b\}$ with $a<b$, write $V_p=c_{ab}/|x_a-x_b|$ and set
\begin{equation}\label{eq:manybody-coordinates}
 y=x_a-x_b,\quad z=x_a+x_b,\quad
 x'=(x_k)_{k\ne a,b},\quad V_p=\frac{c_{ab}}{|y|}.
\end{equation}
In these coordinates the kinetic energy splits as
\begin{equation}
 A=A_y+A_{z,x'},\quad A_y=-2\Delta_y,\quad
 A_{z,x'}=-2\Delta_z-\sum_{k\ne a,b}\Delta_{x_k}.
\end{equation}
For $N=2$, both $x'$ and the sum over $k\ne a,b$ are absent.

Write $\widetilde f(y,z,x')$ for $f$ in these coordinates.
The inverse transformation is given by
\begin{equation}
 x_a=\frac{z+y}{2},\quad x_b=\frac{z-y}{2}.
\end{equation}
The Jacobian gives
\begin{equation}
 dx=2^{-3}\,dy\,dz\,dx',\quad
 \|\widetilde f\|_{L^2_{y,z,x'}}=2^{3/2}\|f\|_2.
\end{equation}
Unless otherwise indicated, $H^2$ and $\|\cdot\|_2$ refer to the
original variables. In pair coordinates we include the Jacobian
in $\|\cdot\|_2$ and retain the same notation for the operators.
Sums over $p,q$ run over unordered pairs. We express each
contribution in the original variables before summing over pairs.

We write $L^2_{z,x'}=L^2(\mathbb R^{3N-3})$ and denote the
corresponding Hilbert-valued Sobolev space by $H^2_y(L^2_{z,x'})$.
For $f\in H^2$, the Sobolev trace of $\widetilde f$ on the
collision set $x_a=x_b$ is
\begin{equation}
 \widetilde f(0,\cdot,\cdot)\in L^2_{z,x'}.
\end{equation}
To evaluate $\widetilde f$ at $y=0$, we use the continuous
$L^2_{z,x'}$-valued representative of
$y\mapsto\widetilde f(y,\cdot,\cdot)$.
The symbol $\delta_0$ below acts only in $y$.

For each pair, the singularity still acts in three relative
coordinates. The profile $D$ is unchanged, with its dilation adjusted for
$A_y=-2\Delta_y$; its scalar coefficient
becomes the function $\widetilde f(0,\cdot,\cdot)$ on the set $x_a=x_b$.
We follow the accumulation strategy of \cref{subsec:accumulation-ideas}, using the one-body
estimates with coefficients in $L^2_{z,x'}$. The preparatory estimates below justify these extensions.

The \emph{additional difficulty} is controlling the other pair
interactions. Applying Hardy's inequality directly to the trace
would require square-integrable first derivatives in $(z,x')$.
The collision set $y=0$ has codimension three.
For $H^2$ data, the Sobolev trace theorem therefore
guarantees only
\begin{equation}
 \widetilde f(0,\cdot,\cdot)\in H^{1/2}_{z,x'}.
\end{equation}
We therefore include the interactions between particles outside
the selected pair in a unitary comparison operator acting only on $(z,x')$. This preserves free propagation in $y$ and allows us to use only the $L^2_{z,x'}$ norm of the trace.

The potential correction involves translated Coulomb weights in $y$ with centers depending on $(z,x')$. \cref{lem:manybody-temporal,lem:manybody-centers} supply the additional temporal and weighted bounds.

\subsection{Preliminary estimates}
\label{subsec:manybody-preliminaries}
Pairwise Hardy inequalities, Cauchy-Schwarz over particle indices, and interpolation give
\begin{equation}\label{eq:manybody-relative-bound}
 \|Vf\|_2
 \le Cc_0N^{3/2}\|A^{1/2}f\|_2
 \le \frac12\|Af\|_2+Cc_0^2N^3\|f\|_2.
\end{equation}
Indeed, each particle occurs in at most $N-1$ pairs, and Cauchy-Schwarz gives
\begin{equation}
 \sum_a\|\nabla_{x_a}f\|_2\le\sqrt N\,\|A^{1/2}f\|_2.
\end{equation}
The Kato-Rellich theorem gives self-adjointness of $H$ on $H^2$. Absorbing the term $\|Af\|_2/2$ and using conservation of $\|U_tf\|_2$ and $\|HU_tf\|_2$, we obtain
\begin{equation}\label{eq:manybody-stability}
 \sup_{t\in\mathbb R}\|U_tf\|_{H^2}
 \le C\bigl(\|Hf\|_2+N^3\|f\|_2\bigr)
 \le CN^3\|f\|_{H^2}.
\end{equation}
For the $N^{3/2}$ potential bound and the $N^3$ stability bound, see also~\cite[Lemma~8 and Theorem~7]{FangWuSoffer2025}.
The quantity $\|Hf\|_2+N^3\|f\|_2$ is preserved by
the exact evolution and by complex conjugation.
The three-dimensional estimates below have constants
independent of the dimension of the coefficient space
$L^2_{z,x'}$.
For the leading singular term, we use the following
Hilbert-valued form of the one-body profile estimate.

\begin{lemma}[Hilbert-valued profile estimate]
\label{lem:manybody-hilbert}
Fix a pair $p$. For $L\in\mathbb N$ and
$a_j\in L^2_{z,x'}$,
\begin{equation}\label{eq:manybody-profile-free}
 \left\|\sum_{j=0}^{L-1}(e^{ij\Delta_y}D)a_j
 \right\|_{L^2_y(L^2_{z,x'})}
 \lesssim
 \left(\sum_{j=0}^{L-1}
 \|a_j\|_{L^2_{z,x'}}^2\right)^{1/2},
\end{equation}
with a constant independent of $L$.
\end{lemma}

\begin{proof}
The estimate, stated in the rescaled time variable,
follows from the proof of \cref{eq:onebody-freeclaim}
by Hilbert-valued Parseval.
\end{proof}

For the first and second remainders, respectively,
we use the following dispersive and dual smoothing estimates.

\emph{Dispersion.}
For $g\in L^1_y(L^2_{z,x'})$,
\begin{equation}\label{eq:manybody-dispersive}
 \|e^{-itA_y}g\|_{L^\infty_y(L^2_{z,x'})}
 \lesssim |t|^{-3/2}
 \|g\|_{L^1_y(L^2_{z,x'})},
 \quad t\ne0.
\end{equation}
This follows from the scalar free kernel and
Minkowski's inequality.

\emph{Dual weighted Kato smoothing.}
For $T>0$ and $G\in L^2((0,T);L^2_{y,z,x'})$,
\begin{equation}\label{eq:manybody-dual-smooth}
 \left\|\int_0^T
 e^{-i(T-t)A_y}|y|^{-1}G(t)\,\dd t\right\|_2
 \lesssim
 \left(\int_0^T\|G(t)\|_2^2\,\dd t\right)^{1/2}.
\end{equation}
Expanding in an orthonormal basis of $L^2_{z,x'}$
extends \cref{eq:onebody-dual-smooth} to this setting.
The integral is interpreted by duality.
Since $A_y=-2\Delta_y$, the time change $\tau=2t$
changes only the constant, which is independent of $T$.

The first remainder also requires the following phase bounds.
The unweighted bounds enter its free accumulation,
and the weighted bound enters its potential correction.

\begin{lemma}[Phase remainder estimates]
\label{lem:manybody-phase}
Fix a pair $p$. For $f\in H^2$ and $0<h\le1$,
the following bounds hold with constants independent of $h$:
\begin{equation}\label{eq:manybody-phase-bounds}
 \begin{aligned}
 \|(e^{-ihV_p}-I+ihV_p)\widetilde f\|_2
 &\lesssim h^{3/2}\|\widetilde f\|_{L^\infty_y(L^2_{z,x'})},\\
\|(e^{-ihV_p}-I+ihV_p)\widetilde f\|_{L^1_y(L^2_{z,x'})}
 &\lesssim h^2\big(\|\widetilde f\|_{L^\infty_y(L^2_{z,x'})}+\|f\|_2\big),\\
 \bigl\||y|(e^{-ihV_p}-I+ihV_p)\widetilde f\bigr\|_2
 &\lesssim h^2\|\widetilde f/|y|\|_2.
 \end{aligned}
\end{equation}
\end{lemma}
\begin{proof}
The phase remainder satisfies
\begin{equation}
 |e^{-ihV_p}-1+ihV_p|
 \le C\min\left(\frac{h}{|y|},\frac{h^2}{|y|^2}\right).
\end{equation}
Splitting the squared $L^2$ integral at $|y|=h$ gives the first bound, as in \cref{eq:onebody-phase-l2}. For the second bound we estimate the integral
\begin{equation}
 Ch^2\int_{\RR^3}
 \frac{\|\widetilde f(y,\cdot,\cdot)\|_{L^2_{z,x'}}}{|y|^2}\,\dd y.
\end{equation}
As in \cref{eq:onebody-phase-spatial}, we use the supremum of the coefficient norm on the unit ball and Cauchy-Schwarz outside it.
For the last estimate, the weight $|y|$ cancels one power of $|y|$ in the denominator of $Ch^2/|y|^2$. The fixed Jacobian is absorbed into the constants throughout.
\end{proof}

The following lemma controls the free accumulation of the third higher-order remainder, allowing a different unitary operator on $L^2_{z,x'}$ on each time interval. Its proof uses fractional Sobolev regularity in time of the exact solution restricted to $y=0$ after removing the free evolution in $(z,x')$.

\begin{lemma}[Time-integrated point source]\label{lem:manybody-temporal}
Let $\varphi_0\in H^2$, $b(t)=(e^{itA_{z,x'}}\widetilde{U_t\varphi_0})(0,\cdot,\cdot)$,
and let $R_j$ be arbitrary unitaries on $L^2_{z,x'}$.
For $T=Lh$ and $0<h\le1$,
\begin{equation}\label{eq:manybody-cell}
 \begin{aligned}
 \left\|\sum_{j=0}^{L-1}\int_{jh}^{(j+1)h}
 ((j+1)h-t)e^{-i(T-t)A_y}\delta_0R_j
 [b(t)-b(jh)]\,\dd t\right\|_2
\le Ch\sqrt T
 \bigl(\|H\varphi_0\|_2+N^3\|\varphi_0\|_2\bigr).
 \end{aligned}
\end{equation}
The constant is independent of $N$ and the unitaries.
\end{lemma}
\begin{proof}
By homogeneity, we may assume
\begin{equation}
 \|H\varphi_0\|_2+N^3\|\varphi_0\|_2=1.
\end{equation}
The stability estimate \cref{eq:manybody-stability} gives, uniformly in $N$,
\begin{equation}
 \sup_{t\in\mathbb R}
\bigl\|e^{itA_{z,x'}}\widetilde{U_t\varphi_0}\bigr\|_{H^2_y(L^2_{z,x'})}
 \lesssim 1.
\end{equation}
Differentiating in time gives
\begin{equation}
\partial_t\bigl(e^{itA_{z,x'}}\widetilde{U_t\varphi_0}\bigr)
 =-i e^{itA_{z,x'}}(A_y+V)\widetilde{U_t\varphi_0}.
\end{equation}
We use the identity and bound
\begin{equation}
 A_y+V=H-A_{z,x'},\quad
 \|A_{z,x'}g\|_2\le\|Ag\|_2,\quad g\in H^2.
\end{equation}
It follows that
\begin{equation}
 \left\|\partial_t
 \bigl(e^{itA_{z,x'}}\widetilde{U_t\varphi_0}\bigr)
 \right\|_2
 \lesssim
 \|H\varphi_0\|_2+\|AU_t\varphi_0\|_2
 \lesssim 1.
\end{equation}
The constants are independent of $N$. Spatial interpolation gives
\begin{equation}\label{eq:manybody-time-increment}
 \|b(t)-b(s)\|_{L^2_{z,x'}}\lesssim |t-s|^{1/4}.
\end{equation}
For the integrated estimate, we apply the one-body trace bound
\cref{eq:onebody-origin-trace} at the spatial origin to a time cutoff
of the difference
\begin{equation}
 e^{itA_{z,x'}}\widetilde{U_t\varphi_0}-\widetilde\varphi_0.
\end{equation}
On $[0,T]$ the cutoff is one, so taking differences of the traces cancels the initial value and gives
\begin{equation}\label{eq:manybody-time-trace}
 \int_0^T\!\int_0^T
 \frac{\|b(t)-b(s)\|_{L^2_{z,x'}}^2}{|t-s|^{3/2}}\,\dd s\,\dd t
 \lesssim T.
\end{equation}
Let $d$ denote the $L^2_{z,x'}$-valued coefficient of $\delta_0$
in \cref{eq:manybody-cell} and extend it by zero outside $[0,T]$.
On each interval $I_j=[jh,(j+1)h)$, we have
\begin{equation}
 d(t)=\bigl((j+1)h-t\bigr)R_j[b(t)-b(jh)],
 \quad \|d(t)\|_{L^2_{z,x'}}\lesssim h^{5/4}.
\end{equation}
The bound follows from the unitarity of $R_j$ and
\cref{eq:manybody-time-increment} with $s=jh$.
For $s,t\in I_j$, we factor out the same
unitary $R_j$ and take differences of the two remaining factors
in turn. This gives
\begin{equation}
 \|d(t)-d(s)\|_{L^2_{z,x'}}
 \le h\|b(t)-b(s)\|_{L^2_{z,x'}}+Ch^{1/4}|t-s|.
\end{equation}
In the squared fractional seminorm, the first term contributes at most $CTh^2$ by \cref{eq:manybody-time-trace}. The second contributes $O(h^3)$ per interval, as in the proof of \cref{eq:onebody-cell}.

For times in different intervals, we bound the squared difference by twice the sum of the squared norms. This also covers the zero extension and requires no relation between the unitaries. By the pointwise bound on $d$, each interval contributes at most
\begin{equation}
 Ch^{5/2}\int_{I_j}\int_{\mathbb R\setminus I_j}
 \frac{\mathrm{d}s\,\mathrm{d}t}{|t-s|^{3/2}}\lesssim h^3.
\end{equation}
Summing over the $L$ intervals and applying the radial Fourier
calculation in \cref{eq:onebody-pointsource-l2} with spectral
parameter $2|\xi|^2$, we obtain
\begin{equation}
 \left\|\int_0^T e^{-i(T-t)A_y}\delta_0\,d(t)\dd t\right\|_2^2
 \lesssim \|d\|_{\dot H^{1/4}(\mathbb R;L^2_{z,x'})}^2
 \lesssim Th^2.
\end{equation}
Taking the square root, we obtain \cref{eq:manybody-cell} by homogeneity.
\end{proof}

For the potential corrections to the first and second
remainders, we use the following fixed-time weighted estimate.
For any measurable $a:\mathbb R^{3N-3}\to\mathbb R^3$
and $|y|g\in L^2$, we have, by extension from a dense class,
\begin{equation}\label{eq:manybody-fixedtime}
 \left\|\frac{e^{-itA_y}g}{|y-a(z,x')|}\right\|_2
 \le (2|t|)^{-1}\||y|g\|_2,\quad t\ne0.
\end{equation}
The proof of \cref{eq:onebody-fixedtime} applies at time $2t$
for each fixed $(z,x')$,
using Hardy's inequality centered at $a(z,x')/(4t)$ in Fourier
space, followed by integration in $(z,x')$.
The constant is independent of $a$.

For the leading term and the third remainder, the potential
correction requires a weighted estimate for time-integrated
point sources, uniform in the center of the Coulomb weight.
The following lemma provides this estimate.
Its proof combines the Gaussian integral formula with
the time integral bound in \cref{eq:onebody-kernel}.
\begin{lemma}[Weighted estimate for a time-integrated point source]
\label{lem:manybody-centers}
Let $a(z,x')\in\mathbb R^3$ be measurable, and let
$c:(0,T)\to L^2_{z,x'}$ be strongly measurable with
$\|c(t)\|_{L^2_{z,x'}}\le\min(h,t)$.
Then
\begin{equation}\label{eq:manybody-pointsource-weight}
 \left\|\frac{1}{|y-a(z,x')|}
 \int_0^T e^{-itA_y}\delta_0c(t)\,\dd t\right\|_2
 \le Ch^{3/4},
\end{equation}
with $C$ independent of $a$, $T>0$, and $h>0$.
\end{lemma}

\begin{proof}

For the point source, the Gaussian integral formula gives, uniformly in $a\in\mathbb R^3$,
\begin{equation}\label{eq:manybody-fresnel}
 \left|\int_{\mathbb R^3}
 \frac{e^{-\varepsilon|y-a|^2}e^{i\alpha|y|^2}}{|y-a|^2}\,\dd y\right|
 \lesssim|\alpha|^{-1/2},\quad \varepsilon>0,\ \alpha\ne0.
\end{equation}
Indeed, putting $y=a+r\omega$, with $r>0$ and $\omega\in\mathbb S^2$,
and pairing $\omega$ with $-\omega$
reduces the radial integral to a Gaussian integral on $\mathbb R$. Expanding the squared weighted norm with this cutoff and using Cauchy-Schwarz in $(z,x')$ bounds it by
\begin{equation}\label{eq:manybody-pointsource-kernel}
 C\int_0^T\int_0^T
\frac{\|c(t)\|_{L^2_{z,x'}}\|c(s)\|_{L^2_{z,x'}}}
 {ts|t-s|^{1/2}}\,\dd s\,\dd t
 \lesssim h^2\int_0^\infty\!\int_0^\infty
 \frac{\dd s\,\dd t}{(h+t)(h+s)|t-s|^{1/2}}
 \lesssim h^{3/2}.
\end{equation}
The last step is the scalar kernel estimate \cref{eq:onebody-kernel}.
Monotone convergence removes the spatial cutoff. The integrable
bound in \cref{eq:manybody-pointsource-kernel} justifies truncation and passage to the limit in time.
\end{proof}

\subsection{Proof of the many-body upper bound}\label{subsec:manybody-proof}

\begin{proof}[Proof of \cref{thm:coulomb-manybody}]
By homogeneity, assume
\begin{equation}\label{eq:manybody-normalization}
 \|H\varphi_0\|_2+N^3\|\varphi_0\|_2=1.
\end{equation}
The bound \cref{eq:manybody-stability} then controls
the exact states in $H^2$ uniformly in time and $N$.
We first assume $T=Lh\le1$.

\emph{Step 1: Decomposition of the local error.}
We apply \cref{eq:onebody-source} to the sum of the pair potentials and first estimate the mixed terms. For distinct pairs $p,q$, choose $k\in p\setminus q$ and $l\in q\setminus p$.
For both disjoint and intersecting pairs, applying Hardy's inequality first in $x_k$ and then in $x_l$ gives
\begin{equation}
\|V_pV_qf\|_2\lesssim\|\nabla_{x_k}\nabla_{x_l}f\|_2.
\end{equation}
Order the pairs arbitrarily. Each phase factor has modulus one and differs from one by at most $h|V_p|$. Telescoping the product of the pair phases twice therefore gives
\begin{equation}\label{eq:manybody-mixed-phase}
 \begin{aligned}
 \left\|
 \left[e^{-ihV}-I-\sum_p(e^{-ihV_p}-I)\right]f
 \right\|_2\le h^2\sum_{p<q}\|V_pV_qf\|_2
 \le CN^3h^2\|Af\|_2.
 \end{aligned}
\end{equation}
For the last inequality, each chosen $(k,l)$ occurs at most $(N-1)^2$ times. The factor $N^3$ then follows from Cauchy-Schwarz in $(k,l)$ and the identity
\begin{equation}
\sum_{k,l}\|\nabla_{x_k}\nabla_{x_l}f\|_2^2=\|Af\|_2^2.
\end{equation}
The same pairwise bound controls the mixed terms in $V^2$.
Applying \cref{eq:manybody-stability} to their time integrals, we bound the total mixed contribution by
\begin{equation}
 CN^3h^2\bigl(\|Hf\|_2+N^3\|f\|_2\bigr).
\end{equation}
In the Dirac coefficient $(\widetilde{U_sf})(0,\cdot,\cdot)$, subtract and add $e^{-isA_{z,x'}}\widetilde f(0,\cdot,\cdot)$. 
Since $A_y=-2\Delta_y$, applying
\cref{eq:onebody-profile-source} at time $2h$ gives
\begin{equation}\label{eq:manybody-local-decomposition}
 \begin{aligned}
& \left\|(P_h-U_h)f
 -\sum_{p=\{a,b\}}\left[
 \frac{c_{ab}}{2}(2h)^{5/4}
 (C_{\sqrt{2h}}D)e^{-ihA_{z,x'}}
 \widetilde f(0,\cdot,\cdot)
 +\sum_{r=1}^3z_p^{(r)}(f)
 \right]\right\|_2\\
 &\le CN^3h^2
 \bigl(\|Hf\|_2+N^3\|f\|_2\bigr).
 \end{aligned}
\end{equation}
The first term in brackets is the leading singular contribution of the pair $p$, with the dilation acting only in $y$. The three higher-order remainders $z_p^{(r)}(f)$ correspond in order to the
three terms in \cref{eq:onebody-three}. In pair coordinates, they are
\begin{subequations}\label{eq:manybody-three}
 \begin{align}
 z_p^{(1)}(f)&=e^{-ihA}(e^{-ihV_p}-I+ihV_p)\widetilde f,\label{eq:manybody-phase-remainder}\\
 z_p^{(2)}(f)&=\int_0^h(h-s)e^{-i(h-s)A}
[4\nabla_yV_p\cdot\nabla_y\widetilde{U_sf}+V_p^2\widetilde{U_sf}]\,\dd s,\label{eq:manybody-regular-remainder}\\
 z_p^{(3)}(f)&=-8\pi c_{ab}
 \int_0^h(h-s)e^{-i(h-s)A}\delta_0
 [(\widetilde{U_sf})(0,\cdot,\cdot)-e^{-isA_{z,x'}}\widetilde f(0,\cdot,\cdot)]\,\dd s.
  \label{eq:manybody-point-remainder}
 \end{align}
\end{subequations}
For the second remainder, with $p=\{a,b\}$, applying Hardy's
inequality in $x_b$ to $\nabla_{x_a}f$ and in $x_a$ to
$\nabla_{x_b}f$ yields
\begin{equation}\label{eq:manybody-localbounds}
 \begin{aligned}
 \bigl\||y|\bigl(4\nabla_yV_p\cdot\nabla_y\widetilde f
                 +V_p^2\widetilde f\bigr)\bigr\|_2\lesssim
 \|\nabla_{x_a}\nabla_{x_b}f\|_2
 +\|\widetilde f/|y|\|_2
 \lesssim\|f\|_{H^2}.
 \end{aligned}
\end{equation}
Here $\nabla_y=(\nabla_{x_a}-\nabla_{x_b})/2$.
As in the one-body case, we first interpret the two time integrals in \cref{eq:manybody-three} by testing against Schwartz functions, with $\delta_0$ acting only in the relative coordinate $y$. Hardy's inequality and Sobolev embedding in $y$ show
that these pairings are continuous in the $H^2$ norm
of the test function. The estimates below show that both integrals represent $L^2$ functions.

\emph{Step 2: Comparison of the propagators.}
Fix $p$. To keep the interactions disjoint from $p$ in the comparison evolution, define the unitary operator on $L^2_{z,x'}$
\begin{equation}\label{eq:manybody-comparison}
 S_p=e^{-ihA_{z,x'}}e^{-ih\sum_{q\cap p=\varnothing}V_q},\quad
 P_h=e^{-ihA_y}S_pe^{-ih\sum_{q\cap p\ne\varnothing}V_q}.
\end{equation}
For the leading term associated with $p$ in \cref{eq:manybody-local-decomposition} and each of the
three remainders in \cref{eq:manybody-three}, let $z_j$ denote its value at $f=U_{jh}\varphi_0$.
For $1\le\ell\le L$, define the partial sum
\begin{equation}\label{eq:manybody-partialsum}
 v_\ell=\sum_{j=0}^{\ell-1}
 e^{-i(\ell-1-j)hA_y}S_p^{\ell-1-j}z_j.
\end{equation}
Applying the same telescoping argument as in
\cref{lem:onebody-propagation}, with the comparison
step $e^{-ihA_y}S_p$, gives
\begin{equation}\label{eq:manybody-propagate}
 \left\|\sum_{j=0}^{L-1}P_h^{L-1-j}z_j\right\|_2
 \le\|v_L\|_2+
 h\sum_{\ell=1}^{L-1}\sum_{q\cap p\ne\varnothing}\|V_qv_\ell\|_2.
\end{equation}
The same accumulation estimate applies to the leading term and
each of the three remainders. We use only the unitarity of $S_p$
on the coefficient space $L^2_{z,x'}$. Since $S_p$ acts only on
$(z,x')$, it commutes with multiplication by $|y|$. Thus
\begin{equation}
 \bigl\|\,|y|S_p g\,\bigr\|_2
 =\bigl\|S_p(|y|g)\bigr\|_2
 =\bigl\|\,|y|g\,\bigr\|_2.
\end{equation}
Each $V_q$ in the correction is a constant multiple of a
translated Coulomb weight in $y$. Since the center may depend
on $(z,x')$, we apply \cref{lem:manybody-centers} to the
coefficients after the unitary action, without commuting $S_p$
with $V_q$.

\emph{Step 3: Accumulation estimates.} We first obtain the free and weighted estimates for the fixed pair $p$, using the preparatory estimates from \cref{subsec:manybody-preliminaries}.

\par\noindent\textbf{Leading singular term.}
Write $f_j=U_{jh}\varphi_0$. The dilation in the relative coordinate
satisfies
\begin{equation}
 e^{-imhA_y}C_{\sqrt{2h}}=C_{\sqrt{2h}}e^{im\Delta_y}.
\end{equation}
Applying \cref{lem:manybody-hilbert} and using unitarity in
$L^2_{z,x'}$, we obtain
\begin{equation}\label{eq:manybody-leading-coefficients}
 \|v_L\|_2\lesssim h^{5/4}
 \left(\sum_{j=0}^{L-1}
 \|\widetilde f_j(0,\cdot,\cdot)\|_{L^2_{z,x'}}^2
 \right)^{1/2}.
\end{equation}
For the correction, we use the point-source representation
in \cref{eq:onebody-profile-source} at time $2h$. In the partial sum
$v_\ell$, the source at elapsed time $mh<t<(m+1)h$ comes from
step $j=\ell-1-m$. Since the evolution in $(z,x')$ is unitary,
the norm of its coefficient is bounded by
\begin{equation}
 C\min(h,t)\|\widetilde f_j(0,\cdot,\cdot)\|_{L^2_{z,x'}}.
\end{equation}
We retain these coefficient norms in the double integral in \cref{eq:manybody-pointsource-kernel} for the joint estimate over pairs in \cref{eq:manybody-leading-weighted-pairs}.

\par\noindent\textbf{Higher-order terms.}
We apply \cref{eq:manybody-propagate} to each remainder in
\cref{eq:manybody-three}. For the first \cref{eq:manybody-phase-remainder}, the unweighted bounds in \cref{lem:manybody-phase} and the dispersive estimate \cref{eq:manybody-dispersive} allow us to repeat the argument of \cref{eq:onebody-first-quadratic}. For the second \cref{eq:manybody-regular-remainder}, we combine
\cref{eq:manybody-localbounds,eq:manybody-dual-smooth}. This gives
\begin{equation}
 \|v_L\|_2\lesssim\sqrt T\,h^{5/6}
 \quad\text{for \cref{eq:manybody-phase-remainder}},\quad
 \|v_L\|_2\lesssim\sqrt T\,h
 \quad\text{for \cref{eq:manybody-regular-remainder}}.
\end{equation}
For both corrections we use \cref{eq:manybody-fixedtime} with the
$|y|$-weighted phase remainder and source term, respectively.
Summing the inverse-time factors as in
\cref{eq:onebody-first-harmonic,eq:onebody-second-harmonic} yields
\begin{equation}
 \|V_qv_\ell\|_2\lesssim h(1+\log\ell),
 \quad q\cap p\ne\varnothing.
\end{equation}

For the third remainder \cref{eq:manybody-point-remainder}, we factor out the common unitary $S_p^L$
and the constant $-8\pi c_{ab}$. The remaining sum has the form
in \cref{lem:manybody-temporal} with
\begin{equation}
 R_j=S_p^{-j-1}e^{-i(j+1)hA_{z,x'}}.
\end{equation}
Under the normalization \cref{eq:manybody-normalization}, we
obtain the bound $Ch\sqrt T$ for the free sum. At elapsed time
$\ell h-t$, the point-source coefficient has $L^2_{z,x'}$ norm
at most $Ch^{1/4}\min(h,\ell h-t)$. By homogeneity, the factor
$h^{1/4}$ multiplies the $h^{3/4}$ bound in
\cref{lem:manybody-centers}, giving
\begin{equation}
 \|V_qv_\ell\|_2\le Ch,\quad q\cap p\ne\varnothing.
\end{equation}

\emph{Step 4: Summation over pairs and completion of the proof.}
We now sum over pairs, retaining the coefficient and source norms
needed to track the dependence on $N$ in
\cref{eq:manybody-accumulation-table}.
Of the $\binom N2$ pairs, exactly $2N-3$ intersect a given pair
$p$, including $p$ itself.
For each exact state $f=U_t\varphi_0$, we retain the $L^2$ bound
from \cref{eq:manybody-normalization} together with the bound on
$\|Af\|_2$,
\begin{equation}
 \|f\|_2\le N^{-3},\quad \|Af\|_2\lesssim1.
\end{equation}
Interpolation gives
\begin{equation}
 \|A^{1/2}f\|_2
 \le\|f\|_2^{1/2}\|Af\|_2^{1/2}
 \lesssim N^{-3/2}.
\end{equation}

\par\noindent\textbf{Leading singular term.}
We estimate the restrictions jointly over all pairs. Let $\xi_i$
be the Fourier variable in $\mathbb R^3$ dual to $x_i$. For
$p=\{a,b\}$, restriction to the collision set amounts to integrating
$\widehat f$ in $\xi_a$ while keeping the sum $k=\xi_a+\xi_b$ and
the remaining Fourier variables fixed. We apply Cauchy-Schwarz
in $\xi_a$ with weight
\begin{equation}
 (N^2+|\xi_a|^2)(N^2+|\xi_b|^2).
\end{equation}
The integral of the reciprocal weight satisfies
\begin{equation}
 \int_{\mathbb R^3}
 \frac{\dd\xi}
 {(N^2+|\xi|^2)(N^2+|k-\xi|^2)}
 \le
 \int_{\mathbb R^3}(N^2+|\xi|^2)^{-2}\,\dd\xi
 =\frac{C}{N}.
\end{equation}
The inequality follows from Cauchy-Schwarz and translation
invariance. Summing the weights over pairs gives
\begin{equation}
 \sum_{a<b}(N^2+|\xi_a|^2)(N^2+|\xi_b|^2)
 \le \left(N^3+\sum_a|\xi_a|^2\right)^2.
\end{equation}
Plancherel and the fixed Jacobian in \cref{eq:manybody-coordinates}
therefore yield
\begin{equation}\label{eq:manybody-normalized-restrictions}
 \left(\sum_{p=\{a,b\}}
 \|\widetilde f(0,\cdot,\cdot)\|_{L^2_{z,x'}}^2
 \right)^{1/2}
 \lesssim N^{-1/2}\|(A+N^3)f\|_2
 \lesssim N^{-1/2}.
\end{equation}
Each summand uses the coordinates associated with $p$.
The last inequality uses the normalized bounds above.
The calculation holds first for smooth functions
and extends to $H^2$ by density.

When summing over pairs, write $v_{\ell,p}$ for the partial
sum in \cref{eq:manybody-partialsum} for the selected
contribution of pair $p$.
For the leading term, Cauchy-Schwarz over pairs in
\cref{eq:manybody-leading-coefficients} gives
\begin{equation}\label{eq:manybody-leading-pair-sum}
 \begin{aligned}
 \sum_p\|v_{L,p}\|_2
 &\lesssim Nh^{5/4}
 \left(\sum_{j=0}^{L-1}\sum_p
 \|\widetilde f_j(0,\cdot,\cdot)\|_{L^2_{z,x'}}^2
 \right)^{1/2}\lesssim N^{1/2}\sqrt T\,h^{3/4}.
 \end{aligned}
\end{equation}
For the weighted partial sums, the input index $j$ is the same
for all pairs at each elapsed time $t$. The unitaries acting on
$(z,x')$ preserve each coefficient norm. Thus, by
\cref{eq:manybody-normalized-restrictions}, the $\ell^2$ norm
of the point-source coefficients over pairs is bounded by
\begin{equation}
 C\min(h,t)
 \left(\sum_p
 \|\widetilde f_j(0,\cdot,\cdot)\|_{L^2_{z,x'}}^2
 \right)^{1/2}
 \lesssim N^{-1/2}\min(h,t).
\end{equation}
Since the kernel estimate is uniform in the center of the weight,
we may take the maximum over $q$ intersecting $p$ before summing
the squared bounds over $p$. Applying Cauchy-Schwarz in $p$
inside the double integral in \cref{eq:manybody-pointsource-kernel}
then gives
\begin{equation}\label{eq:manybody-leading-weighted-pairs}
 \sum_p\max_{q\cap p\ne\varnothing}
 \|V_qv_{\ell,p}\|_2^2
 \lesssim N^{-1}h^{3/2}.
\end{equation}
Counting the intersecting pairs and applying
Cauchy-Schwarz over $p$ bounds the potential correction
in \cref{eq:manybody-propagate}, summed over $p$, by
$CN^{3/2}Th^{3/4}$.

\par\noindent\textbf{First remainder.}
Three-dimensional Sobolev interpolation in $y$ gives
\begin{equation}
 \|\widetilde f\|_{L^\infty_y(L^2_{z,x'})}
 \lesssim\|f\|_2^{1/4}\|A_y\widetilde f\|_2^{3/4}
 \lesssim N^{-3/4}.
\end{equation}
Together with $\|f\|_2\le N^{-3}$, this supplies a factor of
$N^{-3/4}$ in each unweighted bound of \cref{lem:manybody-phase}.
For the weighted bound, Hardy's inequality gives
\begin{equation}
 \|\widetilde f/|y|\|_2\lesssim N^{-3/2}.
\end{equation}
The dispersive argument in \cref{eq:onebody-first-quadratic}
and the pair counts therefore give
\begin{equation}
 CN^{5/4}\sqrt T\,h^{5/6}
 \quad\text{for the total free sum},\quad
 CN^{3/2}Th(1+\log L)
 \quad\text{for its potential correction}.
\end{equation}

\par\noindent\textbf{Second and third remainders.}
For the second remainder, summing the right-hand side of \cref{eq:manybody-localbounds} gives
\begin{equation}\label{eq:manybody-source-pair-sum}
 \begin{aligned}
 \sum_{a<b}
 \left(\|\nabla_{x_a}\nabla_{x_b}f\|_2
       +\left\|\frac{f}{|x_a-x_b|}\right\|_2\right)\lesssim
 N\|Af\|_2+N^{3/2}\|A^{1/2}f\|_2
 \lesssim N.
 \end{aligned}
\end{equation}
We use Cauchy-Schwarz over pairs for the derivative term and
the pairwise Hardy argument in \cref{eq:manybody-relative-bound}
for the Coulomb term. Since the time kernel in
\cref{eq:onebody-second-harmonic} is independent of $p$, we may
sum the weighted source norms at each time before integrating.
Thus, for the second remainder,
\begin{equation}
 \sum_p\max_{q\cap p\ne\varnothing}\|V_qv_{\ell,p}\|_2
 \lesssim N\sum_{j=0}^{\ell-1}\int_{jh}^{(j+1)h}
 \frac{(j+1)h-s}{\ell h-s}\dd s
 \lesssim Nh(1+\log\ell).
\end{equation}
For each $p$, the maximum runs over $2N-3$ pairs, including $p$ itself. Summing the potential correction in \cref{eq:manybody-propagate} over $p$ therefore gives
\begin{equation}
 h\sum_{\ell=1}^{L-1}\sum_p\sum_{q\cap p\ne\varnothing}
 \|V_qv_{\ell,p}\|_2
 \lesssim N(2N-3)h^2\sum_{\ell=1}^{L-1}(1+\log\ell)
 \lesssim N^2Th(1+\log L).
\end{equation}
For both free sums, we add the estimates from Step~3 over all $\binom N2$ pairs. For the correction to the third remainder, we also sum over the $2N-3$ pairs intersecting each $p$.

The preceding estimates establish the bounds in
\cref{eq:manybody-accumulation-table}.
The remaining mixed contribution is bounded by
$CN^3Th$ upon summing the local mixed bound in
\cref{eq:manybody-local-decomposition} over $L$ steps.
Combining all these bounds yields
\begin{equation}\label{eq:manybody-combined}
 \begin{aligned}
 \|(P_h^L-U_T)\varphi_0\|_2
 &\lesssim (N^{1/2}\sqrt T+N^{3/2}T)h^{3/4}
       +N^{5/4}\sqrt T\,h^{5/6}\\
 &\quad+N^2\sqrt T\,h+N^2Th(1+\log L)+N^3Th .
 \end{aligned}
\end{equation}
Unitarity gives the additional bound
\begin{equation}
 \|(P_h^L-U_T)\varphi_0\|_2
 \le 2\|\varphi_0\|_2\le 2N^{-3}.
\end{equation}
If $h>N^{-2}$, this already implies \cref{eq:manybody-shorttime}
since $T\ge h$.
Now suppose $h\le N^{-2}$. We use
\begin{equation}
 N^2h\le N^{3/2}h^{3/4},\quad h(1+\log L)\lesssim h^{5/6}.
\end{equation}
By the first inequality, the first three terms of
\cref{eq:manybody-combined} are bounded by $CN^{3/2}\sqrt T\,h^{3/4}$.
For the remaining terms, we combine the second inequality with
the elementary bounds
\begin{equation}\label{eq:manybody-unitarity-interpolation}
 \begin{aligned}
 \min\{2N^{-3},CN^2Th^{5/6}\}
 \lesssim N^{3/2}T^{9/10}h^{3/4},\quad 
 \min\{2N^{-3},CN^3Th\} \lesssim N^{3/2}T^{3/4}h^{3/4}.
 \end{aligned}
\end{equation}
These follow by taking the weighted geometric means
of the two arguments, with exponents $9/10$ and $3/4$
on the second argument, respectively.
These bounds apply to the total-error estimate since
\begin{equation}
 \min\left\{2N^{-3},\sum_i x_i\right\}
 \le\sum_i\min\{2N^{-3},x_i\},\quad x_i\ge0.
\end{equation}
For $T\le1$, both $T^{9/10}$ and $T^{3/4}$ are bounded by
$\sqrt T$. We thus obtain
\begin{equation}\label{eq:manybody-shorttime}
 \|(P_h^L-U_T)\varphi_0\|_2
 \le CN^{3/2}\sqrt T\,h^{3/4}.
\end{equation}
For $T>1$, the block argument in the proof of
\cref{lem:onebody-remainder} gives $CN^{3/2}Th^{3/4}$,
since \cref{eq:manybody-normalization} holds at every exact block input.
As in \cref{rem:onebody-order}, replacing $\varphi_0$ by $\overline{U_T\varphi_0}$ gives the reverse factor order with
the same normalization.

Finally, we restore the normalization factor. By
\cref{eq:manybody-stability},
\begin{equation}
 \|H\varphi_0\|_2+N^3\|\varphi_0\|_2
 \le CN^3\|\varphi_0\|_{H^2}.
\end{equation}
This proves \cref{eq:manybody-target}.

\end{proof}

\section{Lower bound}
In this section, we prove \cref{thm:lb-atom,thm:lb-mobile}.
We first compare the one-body splitting error with a sum of freely propagated quadrature errors. To bound this sum from below, we restrict its Fourier transform to a single annulus. We then separate the center-of-mass motion and apply the one-body bound to a two-body Coulomb system consisting of an electron and a nucleus. Initially, the electron is in the ground state for each fixed nuclear position, and the nucleus has nonzero mean velocity.

Consider the one-body Hamiltonian in \cref{eq:onebody-setup} and write $r=|x|$. Let $f_j=U_{jh}\varphi_0$ be the exact solution at time $jh$. 
To treat all fixed orders $p\ge1$ in the same way, we associate a quadrature rule with each splitting. For related local error analyses of splitting methods, see, e.g.,~\cite{Lubich2008book,Thalhammer2008}.
We first illustrate the construction for the Lie-Trotter step in \cref{eq:setup-propagators}.
Separating the term $-ihV$ from $e^{-ihV}-I$ in the first identity of \cref{eq:onebody-duhamel} gives
\begin{equation}
 (P_h-U_h)f_j
 =i\underbrace{\left(
   \int_0^h e^{-i(h-t)A}VU_t f_j\dd t
   -h e^{-ihA}Vf_j
 \right)}_{\text{left endpoint quadrature error}}
 +\underbrace{e^{-ihA}(e^{-ihV}-I+ihV)f_j}
             _{\text{potential phase remainder}}.
\end{equation}
Indeed, since $U_0=I$, the term $h e^{-ihA}Vf_j$ is $h$ times
the integrand at $t=0$.

For a general splitting $P_{h,p}$ with $s$ potential
factors, we consider the quadrature rule
\begin{equation}
 \int_0^h g(t)\dd t
 \approx h\sum_{k=1}^s b_k g(u_k h), \quad g(t)=e^{-i(h-t)A}VU_t f_j
\end{equation}
where $g(t)$ is the integrand in Duhamel's formula. Since $p\ge1$, the kinetic times sum to $h$ and $\sum_{k=1}^s b_k=1$.

Number the potential factors from right to left.
The linear term in $e^{-ib_k hV}$ gives the weight $b_k h$. Let $u_k h$ be the total signed kinetic time preceding this factor. Matching the remaining kinetic time $(1-u_k)h$ with $h-t$ in $g(t)$ gives the node $t=u_k h$.
The nodes may coincide or lie outside $[0,h]$.
\begin{center}
\renewcommand{\arraystretch}{1.35}
\setlength{\tabcolsep}{3pt}
\begin{tabular*}{\linewidth}{@{\extracolsep{\fill}}llccl@{}}
\hline
Splitting & One step & Weights $b_k h$ & Nodes $u_k h$ & Quadrature rule\\
\hline
Lie-Trotter & $e^{-ihA}e^{-ihV}$             & $h$       & $0$     & Left endpoint\\
Lie-Trotter & $e^{-ihV}e^{-ihA}$             & $h$       & $h$     & Right endpoint\\
Strang       & $e^{-ihA/2}e^{-ihV}e^{-ihA/2}$ & $h$       & $h/2$   & Midpoint\\
Strang       & $e^{-ihV/2}e^{-ihA}e^{-ihV/2}$ & $h/2,h/2$ & $0,h$   & Trapezoidal\\
\hline
\end{tabular*}
\end{center}

In the splitting, each potential factor acts on the state produced
by the preceding factors. In the quadrature rule, $V$ acts on the
exact solution $U_{u_k h}f_j$.
Let $z_j$ be $i$ times the quadrature error and $v_\ell$ its free
partial sum as in \cref{eq:ideas-partial-sums}. Thus

\begin{equation}\label{eq:lb-quad}
 \begin{aligned}
 z_j&=i\int_0^h e^{-i(h-t)A}VU_t f_j\dd t
       -ih\sum_{k=1}^s b_k e^{-i(1-u_k)hA}VU_{u_k h}f_j,\\
 v_\ell&=\sum_{j=0}^{\ell-1}e^{-i(\ell-1-j)hA}z_j .
 \end{aligned}
\end{equation}
By \cref{lem:lb-free}, the splitting error
$(P_{h,p}^L-U_T)\varphi_0$ differs from the free sum $v_L$ by $o(\sqrt T\,h^{3/4})$ in $L^2$.
Thus, to prove \cref{thm:lb-atom}, it suffices to show that $\|v_L\|_2\ge c\sqrt T\,h^{3/4}$.

Since $\sum_k b_k=1$, we can subtract each sample inside the integral.
After testing against a Schwartz function, we apply the fundamental
theorem of calculus from $u_kh$ to $t$. The derivative used to
obtain \cref{eq:onebody-source} and the decomposition in
\cref{eq:onebody-source-split} give
\begin{equation}\label{eq:lb-int}
 z_j=\sum_k b_k\int_0^h\int_{u_k h}^t
 e^{-i(h-\tau)A}\big[4\pi(U_\tau f_j)(0)\delta_0+G(U_\tau f_j)\big]\dd\tau\dd t .
\end{equation}
We show that both terms belong to $L^2$ after integration.
When $t<u_k h$, reversing the limits of the inner integral
introduces a minus sign. For each test function, we may now
integrate first in $t$ by Fubini's theorem. The resulting
signed weight in $\tau$ is bounded by $h\sum_k|b_k|$
and vanishes outside $|\tau|\le Ch$.

In the $j$th term of $v_\ell$, set $\sigma=jh+\tau$. Then
\begin{equation}
 e^{-i(\ell-1-j)hA}e^{-i(h-\tau)A}
 =e^{-i(\ell h-\sigma)A},
 \quad U_\tau f_j=U_\sigma\varphi_0 .
\end{equation}
The intervals $|\sigma-jh|\le Ch$ have bounded overlap
since their centers are $h$ apart.
Thus, for any subset of the first $\ell$ steps, the combined
weight is $O(h)$ and is supported in $[-Ch,\ell h+Ch]$.

Factoring out $e^{-i\ell hA}$ and applying the dual smoothing
estimate in \cref{eq:onebody-dual-smooth}, we bound the $L^2$
norm of the corresponding regular sum by
\begin{equation}
 Ch\left(\int_{-Ch}^{\ell h+Ch}
 \|rG(U_\sigma\varphi_0)\|_2^2\dd\sigma\right)^{1/2}
 \lesssim h\sqrt T ,
\end{equation}
where we used $\|rG(U_\sigma\varphi_0)\|_2\lesssim1$
and $h\le\ell h\le T$.
Subtracting the regular sum from the corresponding sum in
\cref{eq:lb-quad} shows that the integrated point source also belongs to $L^2$.

\begin{lemma}[Comparison with free propagation]\label[lemma]{lem:lb-free}
Fix $\varphi_0\in H^2(\RR^3)$, a splitting $P_{h,p}$ as above
and $T_0>0$. Uniformly for $T=Lh\le T_0$, the free sum in
\cref{eq:lb-quad} satisfies
\begin{equation}\label{eq:lb-compare}
 \|(P_{h,p}^L-U_T)\varphi_0-v_L\|_2=o(\sqrt T\,h^{3/4})
 \quad\text{as } h\downarrow0 .
\end{equation}
\end{lemma}
\begin{proof}

We first bound the accumulated error from a fixed potential factor.
Fix $k$ and suppose that
an error $g_j$ is added just after the $k$th potential factor
of step $j$, for $0\le j<L$, with
\begin{equation}
 \|g_j\|_2\lesssim h^{3/2},\quad \|rg_j\|_2\lesssim h^2 .
\end{equation}
Consider the $k'$th potential factor of step $\ell$ acting after
this insertion. This includes $\ell=j$ with $k'>k$.
The signed kinetic time between the two factors is
\begin{equation}
 t=(\ell+u_{k'})h-(j+u_k)h .
\end{equation}
To estimate the propagation of $g_j$, we form a reduced product.
We keep all kinetic factors. For each subsequent potential factor,
we retain it if $t=0$ and replace it by $I$ if $t\ne0$.
This allows us to apply \cref{eq:onebody-fixedtime}, which contains
$1/|t|$, to every factor replaced by $I$.

In the reduced product, the input to the $k'$th potential factor
of step $\ell$ has the form
\begin{equation}
 e^{-itA}\widetilde g_j,\quad |\widetilde g_j|=|g_j| .
\end{equation}
Indeed, whenever the signed kinetic time since the insertion of
$g_j$ returns to zero, the free factors since the previous return
(or since the insertion) multiply to $I$. Thus $\widetilde g_j$
is $g_j$ multiplied by the potential factors retained between the
insertion and the $k'$th potential factor of step $\ell$.
Each preserves the pointwise modulus.

We telescope as in the proof of \cref{lem:onebody-propagation}.
For each potential factor replaced by $I$, we use the reduced
product before that factor and the full product afterwards.
By unitarity of the latter and \cref{eq:onebody-fixedtime}, the
corresponding error is bounded by
\begin{equation}
 \|(e^{-ib_{k'} hV}-I)e^{-itA}\widetilde g_j\|_2
 \le Ch\|r^{-1}e^{-itA}\widetilde g_j\|_2
 \lesssim \frac{h}{|t|}\|rg_j\|_2 .
\end{equation}
For fixed $k,k'$, summing $h/|t|$ over the admissible indices
$\ell$ with $t\ne0$ gives $O(1+\log L)$ by harmonic summation.
Since the number of factors is fixed, the total error in replacing
the full product by the reduced product for $g_j$ is
$O(h^2(1+\log L))$.

At time $T$, let $\widetilde g_j$ include all the potential factors
retained in the propagation of $g_j$. Expanding the squared norm gives
\begin{equation}
 \left\|\sum_{j=0}^{L-1} e^{-i(L-j-u_k)hA}\widetilde g_j\right\|_2^2
 =\sum_{j=0}^{L-1}\|g_j\|_2^2
 +\sum_{j\ne j'}\langle\widetilde g_j,
       e^{-i(j-j')hA}\widetilde g_{j'}\rangle .
\end{equation}
The terms with $j=j'$ contribute at most $CLh^3$.
For $j\ne j'$, \cref{eq:onebody-fixedtime} gives
\begin{equation}
 \left|\langle\widetilde g_j,e^{-i(j-j')hA}\widetilde g_{j'}\rangle\right|
 \le \frac{\|rg_j\|_2\|rg_{j'}\|_2}{|j-j'|h}
 \lesssim\frac{h^3}{|j-j'|} .
\end{equation}
Summing over $j\ne j'$ gives $O(Lh^3(1+\log L))$.
Taking the square root and adding the $O(h^2(1+\log L))$ error
for each $j$, we bound the norm of the accumulated error by
\begin{equation}\label{eq:lb-insertion}
 C\sqrt{Lh^3(1+\log L)}+CLh^2(1+\log L)
 \lesssim_{T_0}\sqrt T\,h(1+\log L).
\end{equation}

We now identify the errors generated by the quadrature comparison.
Starting from $\varphi_0$, we keep all kinetic factors and replace
the $k$th potential factor in each step $\ell$ by the update
\begin{equation}
 f\longmapsto f-ib_k hVU_{u_k h}f_\ell .
\end{equation}
By Duhamel's formula and \cref{eq:lb-quad}, one full comparison
step takes $f_\ell+v_\ell$ to
\begin{equation}
 f_{\ell+1}+e^{-ihA}v_\ell+z_\ell=f_{\ell+1}+v_{\ell+1}.
\end{equation}
Thus the comparison state at time $T$ is $U_T\varphi_0+v_L$.

Let $f$ be the comparison state just before the $k$th potential
factor in step $\ell$. For this same input, the two updates differ by
\begin{equation}\label{eq:lb-stage}
 \begin{aligned}
 &e^{-ib_k hV}f-\big(f-ib_k hVU_{u_k h}f_\ell\big)\\
 &=(e^{-ib_k hV}-I+ib_k hV)U_{u_k h}f_\ell +(e^{-ib_k hV}-I)(f-U_{u_k h}f_\ell).
 \end{aligned}
\end{equation}
By linearity, the splitting factor $e^{-ib_k hV}$ also propagates any difference already present in the inputs. Hence the final difference is the sum of the errors in \cref{eq:lb-stage}, each propagated by the remaining splitting factors.

For each fixed $k$, the first term on the right of \cref{eq:lb-stage}
satisfies the two bounds on $g_j$ by
\cref{eq:onebody-phase-l2,eq:onebody-phase-spatial} with $|b_k|h$
in place of $h$. We may therefore apply \cref{eq:lb-insertion}.

For the second term, Duhamel's formula up to time $u_k h$ gives
\begin{equation}
 \begin{aligned}
 f-U_{u_k h}f_\ell
 &=e^{-iu_k hA}v_\ell
    +i\int_0^{u_k h}e^{-i(u_k h-t)A}VU_t f_\ell\dd t-ih\sum_{k'<k}b_{k'} e^{-i(u_k-u_{k'})hA}VU_{u_{k'} h}f_\ell .
 \end{aligned}
\end{equation}
The sum includes exactly the potential factors that have already acted in step $\ell$. A negative kinetic coefficient can give $u_{k'}>u_k$ even when $k'<k$.

Fix an integer $M\ge4\max(1,\max_k|u_k|)$. In \cref{eq:lb-quad} each step has
total absolute weight $O(h)$, so the last $\min(M,\ell)$ terms and the partial step have weight $O_M(h)$. For $\|v\|_{H^2}\le1$ and every real $t$, we have
\begin{equation}\label{eq:lb-cut}
 \|(e^{-ib_k hV}-I)e^{-itA}Vv\|_2\lesssim\sqrt h,\quad
 \|r(e^{-ib_k hV}-I)e^{-itA}Vv\|_2\lesssim h .
\end{equation}
Indeed, split $Vv=-v/r$ into an inner and an outer part using a smooth cutoff equal to one for $r\le h$ and zero for $r\ge2h$, with gradient bounded by $C/h$. Sobolev embedding bounds the inner $L^2$ norm by $C\sqrt h$. The product rule bounds the outer gradient norm by
\begin{equation}
 C\left(h^{-1}\sqrt h+\left(\int_h^\infty r^{-2}\dd r\right)^{1/2}
        +\|\nabla v/r\|_2\right)\lesssim h^{-1/2} .
\end{equation}
Free evolution preserves both norms. The pointwise bound
\begin{equation}
 |e^{-ib_k hV}-1|\le\min\{2,Ch/r\}
\end{equation}
gives an $O(\sqrt h)$ bound for each part, using Hardy's inequality for the outer part. The weighted estimate follows
from $r|e^{-ib_k hV}-1|\le Ch$ and unitarity.

By \cref{eq:onebody-stability}, the exact inputs are uniformly bounded in $H^2$. Multiplication by $O_M(h)$
now gives both bounds needed for \cref{eq:lb-insertion}.
By \cref{eq:onebody-stability} the exact inputs are uniformly bounded in $H^2$.
Multiplication by $O_M(h)$ now gives both bounds needed for \cref{eq:lb-insertion}.

For the older terms, $d=\ell-1-j\ge M$ ensures that the free time
$(\ell-j+u_k)h-\tau$ in \cref{eq:lb-int} is at least $dh/2$.
As in \cref{eq:onebody-second-harmonic}, the $r^{-1}$-weighted norm of the regular part is at most
\begin{equation}
 C\sum_{d=M}^L\frac{h^2}{dh}\le Ch(1+\log L).\notag
\end{equation}
For the point source, the $O(h)$ weight and bounded overlap allow us to apply
the Gaussian cutoff argument in \cref{eq:onebody-fresnel}. The squared weighted norm is bounded by
\begin{equation}\label{eq:lb-tail}
 Ch^2\int_{Mh/2}^\infty\!\int_{Mh/2}^\infty
 \frac{\dd t\dd s}{ts|t-s|^{1/2}}
 \lesssim h^2(Mh)^{-1/2}.
\end{equation}
The last step follows by translating and scaling as in \cref{eq:onebody-kernel}.
Take square roots, apply the phase bound $Ch/r$ and sum over the $L$ steps by unitarity.
Adding the bound in \cref{eq:lb-insertion} gives
\begin{equation}
 \frac{\|(P_{h,p}^L-U_T)\varphi_0-v_L\|_2}{\sqrt T\,h^{3/4}}
 \le C\sqrt{T_0}\,M^{-1/4}
 +C_{M,T_0}h^{1/4}\big(1+\log(T_0/h)\big).\notag
\end{equation}
Since the first constant is independent of $M$, we first choose $M$ large and then $h$ small to make both terms arbitrarily small.
\end{proof}

\begin{proof}[Proof of \cref{thm:lb-atom}]
Set $q=h|\xi|^2$ and $a_j=f_j(0)$. We measure the remainder
on any interval of length $2\pi$ in $q>0$. Rescaling both time integrals in
\cref{eq:lb-int}, the Fourier transform of the point contribution to $v_L$ is
$4\pi(2\pi)^{-3/2}e^{-iT|\xi|^2}$ times
\begin{equation}\label{eq:lb-fourier}
 h^2\left[
 \underbrace{\left(\sum_k b_k\int_0^1\int_{u_k}^t e^{i\tau q}\dd\tau\dd t\right)}_{\text{one step}}
 \underbrace{\sum_{j=0}^{L-1}a_j e^{ijq}}_{\text{accumulation}}
 +O_{L^2_q}(h^{1/4}\sqrt L)\right].
\end{equation}
To bound the error from freezing the trace at $a_j$, fix $\tau$.
Parseval and the trace estimate preceding \cref{eq:onebody-time} give
\begin{equation}
 \begin{aligned}
 \int_0^{2\pi}\left|\sum_{j=0}^{L-1}
 e^{ijq}\big((U_{\tau h}f_j)(0)-a_j\big)\right|^2\dd q
 &=2\pi\sum_{j=0}^{L-1}|(U_{\tau h}f_j)(0)-a_j|^2
 \lesssim Lh^{1/2}.
 \end{aligned}\notag
\end{equation}
The same bound holds on any interval of length $2\pi$.
Since $|e^{i\tau q}|=1$, Minkowski's inequality yields the stated remainder on each such interval.

At a positive integer harmonic the one-step factor is
\begin{equation}\label{eq:lb-harmonic}
 \sum_k b_k\int_0^1\int_{u_k}^t e^{2\pi i n\tau}\dd\tau\dd t
 =-\frac1{2\pi i n}\sum_k b_k e^{2\pi i n u_k}.
\end{equation}
If this vanished for $n=1,\ldots,s$, consistency would imply
\begin{equation}
 \sum_k b_k P(e^{2\pi i u_k})=P(0)
 \quad\text{for every polynomial of degree at most }s .\notag
\end{equation}
But $P(z)=\prod_k(1-e^{-2\pi i u_k}z)$ vanishes at every node and satisfies $P(0)=1$.
Thus the one-step factor stays bounded away from zero on an interval $\mathcal{I}$
centered at some $2\pi n$, $1\le n\le s$, of length less than $2\pi$.

We show that $\mathcal{I}$ captures a fixed fraction of the energy. On the full period, Parseval gives
\begin{equation}\label{eq:lb-energy}
 \int_{2\pi n-\pi}^{2\pi n+\pi}
 \left|\sum_{j=0}^{L-1}a_j e^{ijq}\right|^2\dd q
 =2\pi\sum_{j=0}^{L-1}|a_j|^2\gtrsim_{T_0}L .
\end{equation}
Since $\varphi_0(0)\ne0$, continuity keeps the trace away from zero on some $[0,\delta]$.
At least $\min(1,\delta/T_0)L$ of the times
$jh$, $0\le j<L$, lie there.
Outside $\mathcal{I}$ in this period, $|1-e^{iq}|$ is bounded below. We use
\begin{equation}
 (1-e^{iq})\sum_{j=0}^{L-1}a_j e^{ijq}
 =a_0+\sum_{j=1}^{L-1}(a_j-a_{j-1})e^{ijq}-a_{L-1}e^{iLq} .\notag
\end{equation}
Bounding the reciprocal on the complement of $\mathcal{I}$ and applying Parseval on the full period gives
\begin{equation}\label{eq:lb-arc}
 \int_{[2\pi n-\pi,2\pi n+\pi]\setminus\mathcal{I}}
 \left|\sum_{j=0}^{L-1}a_j e^{ijq}\right|^2\dd q
 \lesssim_{\mathcal{I}} |a_0|^2+|a_{L-1}|^2+\sum_{j=1}^{L-1}|a_j-a_{j-1}|^2
 \lesssim 1+Lh^{1/2}.
\end{equation}
The last bound follows from $1/4$-H\"older continuity of the trace.
The fraction lost is at most $C_{\mathcal{I},T_0}(L^{-1}+\sqrt h)$, hence at most $1/2$ for large $L$ and small $h$.
For bounded $L$, the norms on $\mathcal{I}$ and the period are equivalent on polynomials
of bounded degree in $e^{iq}$, since only the zero polynomial vanishes on an arc.

Thus the leading term in brackets in \cref{eq:lb-fourier} has $L^2(\mathcal{I})$ norm at least
$c\sqrt L$ and absorbs the remainder for small $h$. On the shell $q\in \mathcal{I}$ we have
\begin{equation}
 4\pi|\xi|^2\dd|\xi|=2\pi h^{-3/2}\sqrt q\dd q,\quad q\ge\pi.
\end{equation}
It follows that the squared norm of the point contribution on this shell is at least
\begin{equation}\label{eq:lb-shell}
 c\,\underbrace{h^4}_{\text{squared prefactor}}
 \cdot\underbrace{h^{-3/2}}_{\text{radial measure}}
 \cdot\underbrace{L}_{\text{Fourier energy}}=cT h^{3/2}.
\end{equation}
Taking square roots, subtracting the $O(h\sqrt T)$ regular contribution
and applying \cref{lem:lb-free} proves the theorem.
\end{proof}

\begin{proof}[Proof of \cref{thm:lb-mobile}]
For an electron at $x$ and a nucleus at $R$, take a real normalized
$u\in C_c^\infty(\RR^3)$ and set
\begin{equation}\label{eq:lb-mobile-H}
 A=-\Delta_x-m^{-1}\Delta_R,\quad V=-\frac1{|x-R|},\quad
 \varphi_0(x,R)=\frac{e^{-|x-R|/2}}{\sqrt{8\pi}}\,u(R)e^{iR_1}.
\end{equation}
Here $R_1$ is the first coordinate of $R$. 
For each fixed $R$, the electronic factor is the normalized ground state of the hydrogen Hamiltonian $-\Delta_x-|x-R|^{-1}$.
The phase $e^{iR_1}$ gives the nucleus a nonzero initial mean velocity.

The second derivatives of the electronic factor are $O(|x-R|^{-1})$ near $x=R$ and hence locally square integrable. Exponential decay and the smoothness and compact support of $u$ give $\varphi_0\in H^2(\RR^6)$ with $\|\varphi_0\|_2=1$.
At fixed $R$, completing the square gives
\begin{equation}
 \langle v,(-\Delta_x+V+1/4)v\rangle
 =\left\|\nabla_x v+\frac{x-R}{2|x-R|}v\right\|_2^2 .\notag
\end{equation}
The electronic factor makes the square vanish, so its energy $-1/4$ is minimal.
The nuclear phase produces the current
\begin{equation}
 \frac2m\int_{\RR^3}\operatorname{Im}(\overline{\varphi_0}\nabla_R\varphi_0)\dd x
 =\frac2m|u(R)|^2(1,0,0).\notag
\end{equation}
We now use the relative position $y$ and the center of mass $z$.
The change of variables has Jacobian of modulus one and gives
\begin{equation}
 y=x-R,\quad z=\frac{x+mR}{1+m},\quad
 A=-(1+m^{-1})\Delta_y-\frac{\Delta_z}{1+m},\quad V=-\frac1{|y|} .\notag
\end{equation}
Each kinetic stage separates. Since the kinetic times sum to $T$, the center evolves exactly.

Cancel this common unitary and take the partial inner product in $z$ with
$u(z)e^{iz_1}$. This contraction commutes with the relative factors, so the full error dominates the relative error on
\begin{equation}\label{eq:lb-proj}
 f(y)=\int_{\RR^3}u(z)e^{-iz_1}
 \varphi_0\left(z+\frac{my}{1+m},z-\frac{y}{1+m}\right)\dd z,
 \quad f(0)=\frac1{\sqrt{8\pi}} .
\end{equation}
The partial inner product commutes with weak $y$ derivatives up
to order two, so $f\in H^2(\RR^3)$. The unitary dilation
$y=(1+m^{-1})x$ transforms both relative operators into those
of \cref{eq:onebody-setup} divided by $1+m^{-1}$.
The dilated input is nonzero at the origin. 
We apply \cref{thm:lb-atom} with $h,T,T_0$ divided
by the same factor. Since $m$ is fixed, absorbing
$(1+m^{-1})^{-5/4}$ into $c$ proves \cref{thm:lb-mobile}.
\end{proof}

\begin{rem}[Optimality of the step-size exponent]\label{rem:lb-opt}
A normalized smooth radial bump nonzero at the origin suffices in \cref{thm:lb-atom}. For $m=1$, the atom in \cref{thm:lb-mobile} is an instance of \cref{eq:manybody-setup} with $N=2$ and $c_{12}=-1$. Thus at fixed $T>0$, no fixed finite
splitting of positive formal order with real coefficients improves the exponent $3/4$ guaranteed by Lie-Trotter for the full class
allowing either sign of the couplings.
\end{rem}

\section{End-to-end complexity}\label{sec:end-to-end}
Combining our many-body convergence bound with the
spatial parameter choices in~\cite{FangZhang2026Spatial},
we first determine the number of Lie-Trotter steps
required for the continuum evolution and then estimate
the gate cost after discretization.
Consider $c_{ab}=1$, $T\ge1$, and $0<\eps\le1$,
with $\|\varphi_0\|_2=1$,
$\|\varphi_0\|_{H^2}=O(1)$, and
$\||x|\varphi_0\|_2=O(N^{3/2})$.
By \cref{thm:coulomb-manybody}, the continuum
Lie-Trotter approximation can achieve an error of
at most $\eps$ with
\begin{equation}\label{eq:end-to-end-steps}
 L\asymp N^6T^{7/3}\eps^{-4/3}
\end{equation}
steps of size $h=T/L$. Each step consists of one kinetic and one potential exponential, giving $2L$ factors in total.

The spatial estimates in~\cite{FangZhang2026Spatial}
allow us to choose the periodic cell size and
plane-wave cutoff for the exact evolution with the
nuclear terms omitted.
At this resolution, we assume that the discretized
Lie-Trotter product applied to the normalized projected
input approximates $P_h^L\varphi_0$ to accuracy $\eps$.
The error is measured in the whole-space $L^2$ norm
after zero extension and restoration of the known
scalar phase.
Implementing each factor to accuracy $\eps/(2L)$
in operator norm gives an accumulated implementation
error of at most $\eps$ by telescoping.
Combining the three error estimates gives a whole-space
$L^2$ state error of at most $3\eps$ by the triangle
inequality.

With $L$ as in \cref{eq:end-to-end-steps}, the estimates underlying \cite{FangZhang2026Spatial}
give an $O(1)$ bound on $h$ times the block-encoding normalization of the potential.
With these choices, the circuits in~\cite{SuBerryWiebeEtAl2021}
require $\widetilde O(N)$ gates per factor.
They implement the potential exponential using a linear combination of unitaries (LCU) and quantum signal processing (QSP).
Thus each Lie-Trotter step costs $\widetilde O(N)$ gates, and under the above assumption, the total gate complexity is
\begin{equation}\label{eq:end-to-end-gates}
 \widetilde O(NL)
 =\widetilde O\left(N^7T^{7/3}\eps^{-4/3}\right).
\end{equation}
Here $\widetilde O$ suppresses polylogarithmic
factors. State preparation and measurement are excluded.
At fixed $T$ and $\eps$, the particle-number dependence $\widetilde O(N^7)$ of this conditional bound improves on the corresponding $\widetilde O(N^8)$ qubitization bound. The particle-number exponent $7$ also matches the $p\to\infty$ limit of the exponent $7+5/p$ in our previous higher-order Trotter bounds~\cite{FangZhang2026Spatial}.
Moreover, the exponent $4/3$ of $\eps^{-1}$ is smaller than both $3/2$ for qubitization and $3/2+7/(4p)$ for every fixed Trotter order $p\ge1$.

We note that here we use our spatial discretization estimates~\cite{FangZhang2026Spatial} to make the dependence on the particle number $N$ explicit in
the above comparison. For related basis-set error estimates, see also Berry et al.~\cite{BerryTikkuSimonEtAl2026}, where the dependence on $N$ is partly implicit in the constants.

\section*{Acknowledgments}
This work is supported by the NSF CAREER award DMS-2438074, and the U.S. Department of Energy, Office of Science, Accelerated Research in Quantum Computing Centers, Quantum Utility through Advanced Computational Quantum Algorithms, grant no. DE-SC0025572. 

\paragraph{AI statement.}
The authors independently developed the original one-body proofs (in early 2026) and the proof strategy for the many-body extension.
During final manuscript preparation, ChatGPT 6.2 was subsequently used to assist with
figure preparation, proof checking, and the review of the complexity analysis and lower bound proof. ChatGPT 6.3 was later used for language editing.

\bibliographystyle{unsrt}
\bibliography{yukawa}
\end{document}